\documentclass[12pt,oneside,reqno]{amsart}
\usepackage[T1]{fontenc}
\usepackage{graphicx, tikz-cd,amssymb, amsmath, amsfonts, amsthm, mathtools, xcolor, adjustbox} 
\usepackage{tikz,enumitem}
\usetikzlibrary{matrix,arrows}
\usepackage[most]{tcolorbox}
\usepackage{biblatex} 
\newif\ifproofs
\def\ifGorenstein{\iftrue}
\def\ifThesis{\iffalse} 
\def\ifAnonymous{\iffalse} 
\usepackage{blindtext}
\usepackage[a4paper, margin=1in]{geometry}
\usepackage{hyperref,aliascnt}
\newtheoremstyle{absatz}
    {17pt}{10pt}{}{-1pt}{\scshape\bfseries}{.}{\newline}{}
\usepackage{aliascnt}
\usepackage{hyperref}

\newtheorem{theorem}{Theorem}[section]
\newaliascnt{lemma}{theorem}
\newtheorem{lemma}[lemma]{Lemma}
\aliascntresetthe{lemma}
\newaliascnt{proposition}{theorem}
\newtheorem{proposition}[proposition]{Proposition}
\aliascntresetthe{proposition}
\newaliascnt{remark}{theorem}
\newtheorem{remark}[remark]{Remark}
\aliascntresetthe{remark}
\newaliascnt{example}{theorem}
\newtheorem{example}[example]{Example}
\aliascntresetthe{example}
\newaliascnt{corollary}{theorem}
\newtheorem{corollary}[corollary]{Corollary}
\aliascntresetthe{corollary}
\newaliascnt{claim}{theorem}

\aliascntresetthe{claim}
\newaliascnt{definition}{theorem}
\newtheorem{definition}[definition]{Definition}
\aliascntresetthe{definition}
\newaliascnt{question}{theorem}
\newtheorem{question}[question]{Question}
\aliascntresetthe{question}
\newtheorem{introtheorem}{Theorem}

\numberwithin{equation}{section}
\newcommand{\N}{{\mathbb N}}
\newcommand{\C}{{\mathbb C}}

\newcommand{\K}{{\mathbb K}}

\newcommand{\Z}{{\mathbb Z}}

\newcommand{\fm}{{\mathfrak m}}

\newcommand{\fp}
{{\mathfrak p}}
\newcommand{\fq}
{{\mathfrak q}}

\DeclareMathOperator{\Spec}{Spec}
\DeclareMathOperator{\MaxSpec}{MaxSpec}

\DeclareMathOperator{\Aut}{Aut}

\DeclareMathOperator{\Hom}{Hom}
\DeclareMathOperator{\Ext}{Ext}
\DeclareMathOperator{\Tor}{Tor}
\DeclareMathOperator{\Ann}{Ann}

\DeclareMathOperator{\GKdim}{GK dim}
\DeclareMathOperator{\depth}{depth}
\DeclareMathOperator{\im}{im}
\DeclareMathOperator{\hdet}{hdet}
\DeclareMathOperator{\Mod}{Mod}

\DeclareMathOperator{\Gr}{Gr}

\DeclareMathOperator{\gl}{gldim}
\DeclareMathOperator{\id}{injdim}

\title{A Noncommutative Hochster--Roberts theorem}
\ifAnonymous
\author{}
\else
\author{Catherine St-Pierre}
\address{Department of pure mathematics, University of Waterloo, Waterloo, Canada}
\email{catherine.st-pierre@uwaterloo.ca}
\fi
\subjclass[2020]{Primary 14A22; Secondary 16W22}
\begin{document}

\maketitle

%%%%%%%%%%%%%%%%%%%%%%%%%%%%%%%%%%%%%%%%%%%%%%%%%%%%%%%%%%%%%%
%%%%%%%%%%%%%%%%%%%%%%%%%%%%%%%%%%%%%%%%%%%%%%%%%%%%%%%%%%%%%%
\begin{abstract}
We present a noncommutative analogue to the Hochster--Roberts Theorem for infinite linearly reductive groups. We approach the problem by showing that the Artin--Schelter Cohen--Macaulay \ifGorenstein and Artin--Schelter Gorenstein properties are \else property is\fi very general in flat families parametrized by a smooth, irreducible affine scheme.
We then study how it translates into rings of invariants, obtaining an Artin--Schelter analogue of the Hochster--Roberts Theorem for quantizations of polynomial rings.\medskip

\textbf{Keywords.} Noncommutative algebras, Invariant theory, Artin--Schelter Cohen--Macaulay \ifGorenstein and Gorenstein properties\fi, Quantization of polynomial rings, Flatness.\medskip

\noindent \textbf{2020 MSC:} Primary 	16S38, %14A22, 
Secondary 16W22.
\end{abstract}

%%%%%%%%%%%%%%%%%%%%%%%%%%%%%%%%%%%%%%%%%%%%%%%%%%%%%%%%%%%%%%
%%%%%%%%%%%%%%%%%%%%%%%%%%%%%%%%%%%%%%%%%%%%%%%%%%%%%%%%%%%%%%
\tableofcontents
\section{Introduction}
Homological and dimension-theoretic properties, including Cohen--Macaulayness, Gorensteinness, and regularity, exhibit robust geometric behaviour in commutative algebra and are closely linked to flatness. In particular, under suitable finiteness hypotheses, these properties often persist on a nonempty Zariski-open subset of the base of a flat family; see \cite[Tags 00RD, 0C09 and 02IR]{stacks-project}. Conversely, suitable Cohen--Macaulay and dimension-theoretic assumptions can themselves imply flatness, as illustrated by the miracle flatness theorem. \smallskip 

In this note, we focus on the former phenomenon and investigate its noncommutative analogue. A natural first step is to consider PI algebras, which retain substantial central structure, and quantized analogues of commutative polynomial rings, which provide a natural setting in which geometric and homological techniques from commutative algebra may be extended to noncommutative algebras. More precisely, we show that very general fibres of suitable flat families are Artin--Schelter Cohen--Macaulay. Our main result establishes this phenomenon for flat families parameterized by a smooth irreducible affine scheme.
\begin{introtheorem}\ifGorenstein[\textit{cf.} \autoref{lem::genAS-CM} and \autoref{lem::generic_AS_G_fibres}]\else[\textit{cf.} \autoref{lem::genAS-CM}]\fi\label{introthm::genericity-AS} Let $\K$ be an algebraically closed field, $C$ be a finitely generated commutative regular $\K$-domain and let $ A=\bigoplus_{i\in\N}A_i $
be a Noetherian, finitely generated $\N$-graded $C$-algebra that is %faithfully 
flat over $C$ $ (C= A_0\subseteq Z(A)) $. Suppose that for some maximal ideal $\fq\subseteq C$, the  specialization $A(\fq)$
\[\begin{tikzcd}
A\arrow[r]& A(\fq):=A\otimes_C C/\fq\\
C\arrow[u,hook,"flat"']\arrow[r]&  C/\fq\arrow[u,hook],
\end{tikzcd}\]
is Artin--Schelter Cohen--Macaulay. 
%%%%%%%%%%%%%%%%%%%%%%%%%%%%%%%%%%%%%%%%%%%%%%%%%%%%%%%%%%%%%%
%%%%%%%%%%%%%%%%%%%%%%%%%%%%%%%%%%%%%%%%%%%%%%%%%%%%%%%%%%%%%%
\begin{itemize}
    \item  If $A(\fq)$ satisfies the $\chi$-condition~\cite{artin1994noncommutative}, \textit{e.g.} if $A(\fq)$ is connected Noetherian PI, and $\K$ is uncountable,  
    then $A(\fp):=A\otimes_C C/\fp$ is Artin--Schelter Cohen--Macaulay for very general $\fp\in\MaxSpec(C)$, \textit{i.e.} all $\fp\in\MaxSpec(C)$ in the complement of a countable union of hypersurfaces.
    \item If $A$ is PI, then there exists a nonempty
    Zariski-open set $U\subseteq\Spec C$ such that
    $A(\fp):=A\otimes_C C/\fp$ is  Artin--Schelter Cohen--Macaulay for every closed point
    $\fp\in U$.
    \ifGorenstein{\item If $A$ is PI and $A(\fq)$ is further Artin--Schelter Gorenstein, then there exists a nonempty
    Zariski-open set $U\subseteq\Spec C$ such that
    $A(\fp):=A\otimes_C C/\fp$ is  Artin--Schelter Gorenstein for every closed point
    $\fp\in U$.}\fi
\end{itemize}
\end{introtheorem}
%%%%%%%%%%%%%%%%%%%%%%%%%%%%%%%%%%%%%%%%%%%%%%%%%%%%%%%%%%%%%%
%%%%%%%%%%%%%%%%%%%%%%%%%%%%%%%%%%%%%%%%%%%%%%%%%%%%%%%%%%%%%%
We then study how this affects invariant theory.
In commutative rings, invariant theory has motivated many developments in arithmetic, algebra and algebraic geometry. Accordingly, a natural question that arises is how the results of this field extend to noncommutative rings. In this note, we explore how to generalize the Hochster--Roberts Theorem to some noncommutative algebras.\smallskip

The classical Hochster--Roberts Theorem~\cite{hochster1974rings} states that if $\K$ is a field, $G$ is a linearly reductive group and $V$ is a finite-dimensional rational representation, then the ring of invariants $\K[V]^G$ is Cohen–Macaulay. While there is no ambiguity on what \textit{Cohen--Macaulay} means for commutative rings, two definitions can be unfolded when it comes to noncommutative rings: \textit{Cohen--Macaulay} (sometimes referred to as \textit{GK-Cohen--Macaulay}~\cite{rogalski2024artin}) and \textit{Artin--Schelter Cohen--Macaulay} (see  \autoref{def::Cohen--Macaulay}). With regard to the latter, we  demonstrate the theorem infra.
%%%%%%%%%%%%%%%%%%%%%%%%%%%%%%%%%%%%%%%%%%%%%%%%%%%%%%%%%%%%%%
%%%%%%%%%%%%%%%%%%%%%%%%%%%%%%%%%%%%%%%%%%%%%%%%%%%%%%%%%%%%%%
\begin{introtheorem}[Very general AS Hochster--Roberts Theorem for quantization of polynomial rings,
\textit{cf.}~\autoref{thm::Hochster-commutative-deformation}
]\label{thm::intro_Hochster-commutative-deformation}
    Let $\K$ be an algebraically closed field and let $C$ be a finitely generated commutative regular $\K$-domain. Further, let $ A=\bigoplus_{i\in\N}A_i $ be a Noetherian, finitely generated $\N$-graded $C$-algebra that is %faithfully 
    flat over $C$ $ (C= A_0\subseteq Z(A)) $. Suppose that for some maximal ideal $\fq\subseteq C$, the fibre $A(\fq)$ is a regular commutative algebra, and let $G\leq \Aut_{\mathrm{gr}}(A)$ be a linearly reductive group that acts rationally on $A$ and acts trivially on $C$.
    \begin{itemize}
        \item \textbf{(The uncountable case.)} If $\K$ is uncountable, %of characteristic $0$, 
        then $A^G\otimes_C C/\fp$ is Artin--Schelter Cohen--Macaulay for very general $\fp\in\MaxSpec(C)$. %(\textit{i.e.} $\fp\in\MaxSpec(C)$ in the complement of a countable union of hypersurfaces).
        \item \textbf{(The PI case.)} 
        If $A$ is PI, then there is a non-empty Zariski open set $U\subseteq \Spec C$ such that for any closed point $\fp\in U$,  $A^G\otimes_C C/\fp$ is Artin--Schelter Cohen--Macaulay.
    \end{itemize}
\end{introtheorem}
%%%%%%%%%%%%%%%%%%%%%%%%%%%%%%%%%%%%%%%%%%%%%%%%%%%%%%%%%%%%%%
%%%%%%%%%%%%%%%%%%%%%%%%%%%%%%%%%%%%%%%%%%%%%%%%%%%%%%%%%%%%%%
This notably includes parametric families of skew polynomial rings (see \autoref{ex::parametrisation_skew_CM}). \smallskip

%\subsection{Folklore \& previous work} 
It is intuitive and wishful to think that some invariant-theoretic results can be extended to noncommutative rings. This expectation is borne out in many cases: considerable foundational results in invariant theory admit a noncommutative extension. This is notably the case for the Chevalley--Shephard--Todd Theorem, which has been generalized to skew polynomial rings~\cite{kirkman2010shephard}.
This theorem characterizes when the invariant subring of a polynomial ring under a group action is regular: it occurs precisely when the acting group is generated by pseudo-reflections. In the skew polynomial rings setting, Kirkman, Kuzmanovich, and Zhang extended this result for finite groups by introducing the notion of \textit{quasi-reflections}~\cite{kirkman2008rigidity,kirkman2010shephard}. Examples further include successful extensions of the Watanabe Theorem and the Stanley Theorem, providing conditions that guarantee that rings of invariants induced by the action of finite groups and Hopf algebras are Artin--Schelter Gorenstein~\cite{jing1998gorensteinness,kirkman2009gorenstein}.
%Notably, Jing and Zhang showed subrings of invariants under the action of \textbf{finite groups} of some quantum algebras, Weyl algebras, and  universal enveloping algebras are GK--Cohen--Macaulay~\cite[Theorem 0.1, 0.3 \& 0.5]{jing1998gorensteinness}.
\smallskip

While studying invariants under the action of a Hopf algebra, Kirkman, Kuzmanovich and Zhang demonstrated that if
\begin{itemize}    
    \item  $\mathcal H = \K[G]$, where $\K$ is a field of characteristic 0, and $G$ is a finite group (and thus $\mathcal H$ is a finite-dimensional semisimple Hopf algebra) and
    \item $A=\bigoplus_{i\in\N} A_i$ is a connected $\N$-graded Noetherian Artin–Schelter Gorenstein algebra endowed with the structure of a left $\mathcal H$-module algebra, where each graded component $A_i$ is a left $\mathcal H$-module,
\end{itemize}
then $A^\mathcal H = A^G$ is Artin–Schelter Cohen--Macaulay~\cite[Lemma 3.2 (b)]{kirkman2009gorenstein}. Their 
%Kirkman, Kuzmanovich and Zhang's 
result is more general than what is singled out above, but for the purposes of group invariants, they furnish an Artin--Schelter analogue of the Hochster--Roberts Theorem for \textbf{finite groups} and Noetherian connected $\N$-graded algebras in characteristic 0. In particular, when $A$ is a skew polynomial ring and $G\leq \Aut_{\mathrm{gr}}(A)$ is finite with $K\subseteq H\subseteq G$, where $K$ is generated by the quasi-reflections of $H$, and $H$ is the kernel of the homological determinant ($\hdet$,~\cite[Definition 2.3]{jorgensen2000gourmet}), we can summarize the following correspondence:
%%%%%%%%%%%%%%%%%%%%%%%%%%%%%%%%%%%%%%%%%%%%%%%%%%%%%%%%%%%%%%%%%%%%%%%%%%%%%%%%%%%%%%%
\[\begin{tikzcd}
G \arrow[d, no head]&
& A^G & (\text{AS Cohen--Macaulay})\text{\cite[Lemma 3.2 (b)]{kirkman2009gorenstein}
}\\
H \arrow[d, no head] \arrow[r, "\hdet"] & 1     & (A^K)^{H/K}\cong A^H
\arrow[u, phantom, sloped, "\supseteq"]          & (\text{AS Gorenstein})
\text{\cite[Theorem 0.2]{kirkman2009gorenstein}}     \\
K                                      &       & A^K \arrow[u, phantom, sloped, "\supseteq"]        & (\text{AS regular})\text{\cite[Theorem 1.1]{kirkman2010shephard}}        \\
&       & A\arrow[u, phantom, sloped, "\supseteq"]            &                 
\end{tikzcd}\]
%%%%%%%%%%%%%%%%%%%%%%%%%%%%%%%%%%%%%%%%%%%%%%%%%%%%%%%%%%%%%%%%%%%%%%%%%%%%%%%%%%%%%%%
Now this picture is limited to finite groups in characteristic $0$.
When $G$ is a finite group,
$A$ is finitely generated as an $A^G$-module~\cite[Theorem 4.4.2]{montgomery1993hopf}. This guarantees that the local cohomology modules of $A$ and $A^G$ are \textit{compatible} (see \autoref{theorem::fg_local_cohomology}). 
This compatibility gives leverage to prove $A^G$ is Artin--Schelter Cohen--Macaulay whenever $A$ is Artin--Schelter Gorenstein~\cite[Lemma 1.7, Lemma 2.5, Lemma 3.2]{kirkman2009gorenstein}.
However, this observation may not extend to infinite groups. As highlighted by the next example, $A$ need not be finitely generated as an $A^G$-module when $G$ is not finite.
%%%%%%%%%%%%%%%%%%%%%%%%%%%%%%%%%%%%%%%%%%%%%%%%%%%%%%%%%%%%%%
%%%%%%%%%%%%%%%%%%%%%%%%%%%%%%%%%%%%%%%%%%%%%%%%%%%%%%%%%%%%%%
\begin{example}[Torus action on the quantum plane]
    Consider $A = \C\langle x,y\rangle/(xy-2yx)$ with a torus action defined by $\lambda \cdot x = \lambda x$, $\lambda \cdot y = y/\lambda $ for $\lambda\in  \C^\times$. The $\C^\times$-invariants of $A$ are $\C[xy]$, which is a polynomial ring in one variable, and $A$ is not finitely generated as a $\C[xy]$-module.
\end{example}
%%%%%%%%%%%%%%%%%%%%%%%%%%%%%%%%%%%%%%%%%%%%%%%%%%%%%%%%%%%%%%
%%%%%%%%%%%%%%%%%%%%%%%%%%%%%%%%%%%%%%%%%%%%%%%%%%%%%%%%%%%%%%
\begin{remark}
    The approach of Kirkman, Kuzmanovich, and Zhang depends on the existence and structure of a dualizing complex of $A^{H}$, where $H$ denotes the subgroup of $G$ with trivial homological determinant. A connected and Noetherian Artin-Schelter Cohen–Macaulay algebra $A$ admits a balanced dualizing complex if and only if it is a graded factor of an AS Gorenstein algebra~\cite[Theorem 1.6]{jorgensen1999properties}. This condition is always satisfied when $A$ is an FBN Artin–Schelter Cohen–Macaulay algebra~\cite[Theorem 2.1]{jorgensen1999properties}.
\end{remark}
%%%%%%%%%%%%%%%%%%%%%%%%%%%%%%%%%%%%%%%%%%%%%%%%%%%%%%%%%%%%%%
%%%%%%%%%%%%%%%%%%%%%%%%%%%%%%%%%%%%%%%%%%%%%%%%%%%%%%%%%%%%%%
In this document, we aim to subsume the finiteness hypothesis on $ G $ within the more general setting in which $ G \leq \Aut_{\mathrm{gr}}(A) $ is an arbitrary linearly reductive group. Consequently, the hypothesis that $ A $ is Artin--Schelter Gorenstein shall be strengthened. To mimic the original Hochster--Roberts Theorem while addressing important classes of rings in noncommutative algebraic geometry, we instead consider quantizations of polynomial rings as done in \autoref{thm::intro_Hochster-commutative-deformation}. 
%%%%%%%%%%%%%%%%%%%%%%%%%%%%%%%%%%%%%%%%%%%%%%%%%%%%%%%%%%%%%%
%%%%%%%%%%%%%%%%%%%%%%%%%%%%%%%%%%%%%%%%%%%%%%%%%%%%%%%%%%%%%%
\subsection{Sommaire}
This document is organized as follows. In \autoref{sec::conventions}, we review conventions and definitions. In \autoref{sec::preambule}, \autoref{sec::genericity-CM} and \autoref{sec::git}, we consider a $\K$-algebra $A$ 
flat over a central subring $C$. In \autoref{sec::preambule}, we present several observations on the functor $\Ext_A(-,A)$.
In \autoref{sec::genericity-CM}, 
we prove that Artin--Schelter Cohen--Macaulayness 
persists over very general specializations of $A$ over $C$, when $C$ is an affine regular $\K$-domain, thereby establishing the first part of \autoref{introthm::genericity-AS}. 
\ifGorenstein We then present similar results for Artin--Schelter Gorensteinness for PI rings. \fi
Finally, in \autoref{sec::git}, we prove \autoref{thm::intro_Hochster-commutative-deformation} by exploiting the genericity of Artin--Schelter Cohen--Macaulayness. We show that, under suitable hypotheses, the existence of a single regular commutative fibre of $A$ over $C$ is sufficient to conclude that the corresponding fibres of the invariant subring $A^G$ are Artin--Schelter Cohen--Macaulay for very general points of the base. This extends the Hochster--Roberts Theorem to certain noncommutative algebras by leveraging its classical commutative counterpart.
%%%%%%%%%%%%%%%%%%%%%%%%%%%%%%%%%%%%%%%%%%%%%%%%%%%%%%%%%%%%%%
%%%%%%%%%%%%%%%%%%%%%%%%%%%%%%%%%%%%%%%%%%%%%%%%%%%%%%%%%%%%%%
\subsection{Acknowledgments}
\ifAnonymous
This section is currently commented out for the policy of double-anonymous refereeing.
\else
The author would like to thank Jason Bell and Matthew Satriano for their constant support and supervision, for suggesting the problem, and for offering insightful comments on the manuscript. The author would also like to thank Ben Webster and Jack Jia for their useful conversations on homological algebra, Kaleb Ruscitti for discussions on upper semi-continuity and OGS for their generous support.
\fi
%%%%%%%%%%%%%%%%%%%%%%%%%%%%%%%%%%%%%%%%%%%%%%%%%%%%%%%%%%%%%%
%%%%%%%%%%%%%%%%%%%%%%%%%%%%%%%%%%%%%%%%%%%%%%%%%%%%%%%%%%%%%%

\section{Préambule}\label{sec::conventions}
\subsection{Conventions}\label{sec::notation}
In this note, all rings are assumed to be algebras over a field $\K$, 
unless stated otherwise, and ring homomorphisms are assumed to be $\K$-linear. 
When $A$ is an $\N$-graded $\K$-algebra, we write $A=\bigoplus_{i\in \N} A_i$ such that $A_iA_j \subseteq A_{i+j}$ for all $i,j\in \N$ and  $ A_{\geq n} := \bigoplus_{i\geq n} A_i$, where the graded irrelevant  ideal is $\fm = A_{\geq 1}$. 
We say that $A$ is connected if $A_0 = \K$ and locally finite if $\dim_\K A_i < \infty$ for all $i$. %A ring $A$ is fully bounded if for every prime ideal $P$, $A/P$ is left and right Goldie. 
A ring $A$ is said to satisfy a polynomial identity, denoted $A$ is PI, if there exists a nonzero polynomial $p\in \K\langle x_1,\dots,x_n\rangle$ for some $n\in \N$ such that for every $a_1,\dots a_n\in A$, $p(a_1,\dots, a_n)=0$. If $A$ is a ring with $C\subseteq Z(A)$, we say $A$ is an \textit{affine} $C$-algebra if $A$ is finitely generated as a $C$-algebra. \\

In section \ref{sec::git}, we consider groups acting on an $\K$-algebra. We denote the set of automorphisms and graded automorphisms of $A$ by $\Aut(A)$ and $\Aut_{\mathrm{gr}}(A)$, respectively. Hereinafter, $\Mod(A)$ (\textit{resp.} $\Mod_{f.g.}(A)$) denotes the category of left modules (\textit{resp.} finitely generated  left modules) over an algebra $A$ and $\Gr(A)$ the category of graded modules. Right $A$-modules are identified with left modules over the opposite algebra $A^{\mathrm{op}}$. For $M\in \Mod(A)$, we use the Gelfand–Kirillov dimension as an expression of the growth of $M$.
%%%%%%%%%%%%%%%%%%%%%%%%%%%%%%%%%%%%%%%%%%%%%%%%%%%%%%%%%%%%%%%%%%%%%%%%%%%%%%%%%%%%%%%
\begin{definition}
    Let $\K$ be a field and $A$ be an affine $\K$-algebra. The \textbf{Gelfand–Kirillov dimension} (GK-dimension) of a left $A$-module $M$ is the supremum taken over all finite-dimensional subspaces $N\subseteq M$ and all frames $V\subseteq A$ (\textit{i.e.} $1_A\in V$ a finite-dimensional $\K$-vector subspace of $A$ that generates $A$):
    $$\GKdim_\K  M_A =\sup _{V,N}\limsup _{n\to \infty }\log _{n}\dim _{\K}V^{n}N.$$
\end{definition}
%%%%%%%%%%%%%%%%%%%%%%%%%%%%%%%%%%%%%%%%%%%%%%%%%%%%%%%%%%%%%%%%%%%%%%%%%%%%%%%%%%%%%%%
\begin{remark}\label{rem::fibre_same_dim}
    Let $\K$ be a field and let $C$ be a commutative affine  $\K$-domain. If $A$ is a $\N$-graded flat affine $C$-algebra $(C= A_0\subseteq Z(A))$. Then the GK--dimension is constant on all closed fibres, meaning
    $$\GKdim_{(C/\fq)} A \otimes_C C/\fq = \GKdim_{(C/\fp)} A \otimes_C C/\fp$$ 
    for all $\fp,\fq\in \MaxSpec C$. 
    Since $ A=\bigoplus_{i\ge0}A_i $ is flat over $C$, each graded component $A_i$, being a direct summand of $A$, is flat over $C$. Each $A_i$ is also finitely generated, so it is a finitely generated projective $C$-module. Because $C$ has a connected spectrum, $A_i$ has a constant rank $r_i$. % When C is a polynomial ring : by Quillen–Suslin, $A_i$ is free, \textit{i.e.} $ A_i\cong C^{r_i}. $
    Consequently, for every maximal ideal $\fp\subset C$, $$ \dim_{C/\fp}\left(A_i\otimes_C C/\fp\right)=r_i. $$ Thus every closed fibre $A(\fp):=A\otimes_C C/\fp $ has the same Hilbert function $$ \dim_{C/\fp}(A(\fp))_i=r_i. $$
    In particular, $(A(\fp))_0\cong C/\fp$
    so $A(\fp)$ is nonzero.

    Since each fibre is an affine locally finite $\mathbb N$-graded algebra, its GK-dimension is determined by 
    $$ \operatorname{GKdim}_{C/\fp}A(\fp)=\limsup_{n\to\infty} \frac{\log(\sum_{i=0}^{n}r_i)}{\log n}, $$ 
    and is independent of $\fp$.   Therefore, $$  \operatorname{GKdim}_{C/\fp}(A\otimes_C C/\fp)
    = \operatorname{GKdim}_{C/\fq}(A\otimes_C C/\fq) $$ for every $\fp,\fq\in \MaxSpec C$.
\end{remark}

%%%%%%%%%%%%%%%%%%%%%%%%%%%%%%%%%%%%%%%%%%%%%%%%%%%%%%%%%%%%%%
%%%%%%%%%%%%%%%%%%%%%%%%%%%%%%%%%%%%%%%%%%%%%%%%%%%%%%%%%%%%%%
\subsubsection{Cohomology}
The main properties considered in these notes are cohomological, specifically those pertaining to projective and injective resolutions of modules. The length of such a resolution, up to quasi-isomorphism, is bounded above by the global or injective dimension.
%%%%%%%%%%%%%%%%%%%%%%%%%%%%%%%%%%%%%%%%%%%%%%%%%%%%%%%%%%%%%%
\begin{definition}
    The (left) \textbf{global dimension} of an algebra $A$ is 
    $$\gl_A(A) = \sup_{M\in \Mod(A)}(\inf\{n\mid \exists\  \underbrace{0\to P_n\to P_{n-1}\to\dots\to P_1\to P_0}_{\text{projective resolution}}\to M\to0\})\in \N\cup\{\infty\}$$
    and the (left) \textbf{injective dimension} of an $A$-module $M$ is
    $$\id_A(M) =(\inf\{n\mid \exists \ 0\to M\to\underbrace{  I_0\to I_{1}\to\dots\to I_n\to0}_{\text{injective resolution}}\})\in \N\cup\{\infty\}.$$
    The right analogue can be defined with $\Mod(A^{\mathrm{op}})$.
\end{definition}
%%%%%%%%%%%%%%%%%%%%%%%%%%%%%%%%%%%%%%%%%%%%%%%%%%%%%%%%%%%%%%
%%%%%%%%%%%%%%%%%%%%%%%%%%%%%%%%%%%%%%%%%%%%%%%%%%%%%%%%%%%%%%
When $A$ is $\N$-graded and $N$ and $M$ are graded $A$-modules, we use
$\underline\Hom_A(N,M)$ and $\underline\Ext_A^i(N,M)$ to indicate that
the $\Hom$ and $\Ext$ groups carry their natural graded structures.
%%%%%%%%%%%%%%%%%%%%%%%%%%%%%%%%%%%%%%%%%%%%%%%%%%%%%%%%%%%%%%%
%%%%%%%%%%%%%%%%%%%%%%%%%%%%%%%%%%%%%%%%%%%%%%%%%%%%%%%%%%%%%%
\begin{definition}
    In the case where $A$ is graded with $\fm = A_{\geq 1}$, the $\mathbf{i^{th}}$ \textbf{local cohomology}~\cite{jorgensen1997local} of a left $A$-module $M$ is defined as
    $$H_{\fm}^i(M):= R^i\Gamma_\fm(M) = \varinjlim_n \underline\Ext_A^i(A/A_{\geq n},M),$$
    where the $\Gamma_\fm$ functor is defined as
    $$\Gamma_\fm(M)=\{m\in M\mid A_{\geq n}m = 0 \text{ when } n\gg 0\}.$$ 
\end{definition}
%%%%%%%%%%%%%%%%%%%%%%%%%%%%%%%%%%%%%%%%%%%%%%%%%%%%%%%%%%%%%%
%%%%%%%%%%%%%%%%%%%%%%%%%%%%%%%%%%%%%%%%%%%%%%%%%%%%%%%%%%%%%%
As hinted, the core of this document examines cohomological properties of the algebras described herein.
%%%%%%%%%%%%%%%%%%%%%%%%%%%%%%%%%%%%%%%%%%%%%%%%%%%%%%%%%%%%%%
%%%%%%%%%%%%%%%%%%%%%%%%%%%%%%%%%%%%%%%%%%%%%%%%%%%%%%%%%%%%%%
\begin{definition}[{Cohomological properties of $\K$-algebras 
and their Artin--Schelter equivalence~{\cite{artin1987graded,rogalski2024artin}~\cite[definition 3.1]{walton2019quadratic}}}]\label{def::Cohen--Macaulay} 
    Let $A$ be a $\K$-algebra of finite GK-dimension, and let $B$ be a  locally finite $\N$-graded $\K$-algebra with $\fm = B_{\geq 1}$. Then, we say:
    \begin{itemize}
        \item $A$ is \textbf{GK--Cohen--Macaulay} \textbf{(GK--CM)} if
        all finitely generated, nonzero left (or right) $A$-modules $M$ satisfy 
        \begin{itemize}
            \item[] $j_A(M) +\GKdim_\K M = \GKdim_\K A,$
        \end{itemize}
        where $j_A(M) := \inf\{i\mid \Ext^i_A(M,A)\neq 0\}$ is the \textit{grade number} of $M$.
        \item $B$ is \textbf{Artin--Schelter Cohen--Macaulay (AS Cohen--Macaulay or AS-CM)}
        if there exists $d\in \N$ such that \begin{center}
        $H_{\fm}^i(B) = H_{\fm^{op}}^i(B^{op}) =0$
        \end{center}
        for all $i\neq d$.
        \item  $B$ is \textbf{Artin--Schelter Gorenstein (AS Gorenstein)} if $B$ is connected over $\K$, $\id_B(B)=\id_{B^{op}}(B^{op})=d<\infty$ with
        \begin{itemize}[leftmargin=.5 cm]
            \item $\underline\Ext^i_{B}(_B\K,B) \cong \begin{cases}
            \K_B(l) &\text{if } i=d\\
            0&\text{otherwise},
            \end{cases} $
            \item$\underline\Ext^i_{B^{op}}(\K_B,B^{op}) \cong \begin{cases}
            _B\K(l) &\text{if } i=d\\
            0&\text{otherwise},
            \end{cases} $
        \end{itemize}
         for some $l\in \Z$.
        \item $B$ is \textbf{Artin--Schelter regular (AS regular)}
         if 
         \begin{itemize}
        \item $B$ is AS Gorenstein and
            \item $\gl(B),\gl(B^{op})<\infty$.
         \end{itemize}
    \end{itemize}
\end{definition}
%%%%%%%%%%%%%%%%%%%%%%%%%%%%%%%%%%%%%%%%%%%%%%%%%%%%%%%%%%%%%%
%%%%%%%%%%%%%%%%%%%%%%%%%%%%%%%%%%%%%%%%%%%%%%%%%%%%%%%%%%%%%%
When $B$ is of finite GK-dimension, graded, connected,  Noetherian and fully bounded (FBN, \textit{e.g.}, Noetherian PI rings), we have the following equivalences among homological properties~\cite{jorgensen1999properties} 
$$\begin{tikzcd}
& \depth B = \GKdim B\arrow[rd, Leftrightarrow] &    \\
\text{AS-CM} \arrow[ru, Leftrightarrow] \arrow[rr, Leftrightarrow] &         & \mathrm{IG}
\end{tikzcd}$$
where
$$\depth B = \min\{i\mid\Ext_B^i(\K,B)\neq 0\}$$
and
where $\mathrm{IG}$ denotes the grade inequality for all finitely generated modules $M$
$$j_B(M) +\GKdim M \leq \GKdim B.$$
%%%%%%%%%%%%%%%%%%%%%%%%%%%%%%%%%%%%%%%%%%%%%%%%%%%%%%%%%%%%%%
%%%%%%%%%%%%%%%%%%%%%%%%%%%%%%%%%%%%%%%%%%%%%%%%%%%%%%%%%%%%%%
\begin{remark}\label{rem::inequality_depth_fbn_cm}
    In particular when $B$ is connected and FBN (\textit{e.g.} Noetherian and PI), % gives \chi^\circ
    \begin{equation*}
    \depth(B) \underset{\text{\cite[Proposition 4.3]{jorgensen1997local}}}{=} \inf R\Gamma_\fm(B). 
    \end{equation*}
    If $\depth(B) \geq \GKdim B$, then
    \begin{equation}\label{eq::depth-2nd-equality}
        \depth(B) = \inf R\Gamma_\fm(B) = \sup R\Gamma_\fm(B) = \GKdim B
    \end{equation}
    and $H_\fm(B)$ is concentrated in $\GKdim B$~ (see~\cite[Theorem 2.2 : (2),(3)$\implies$(1)]{jorgensen1999properties} ). In the case where the ring $B$ is further Artin--Schelter Gorenstein, it follows that 
    $$\depth(B) = \mathrm{id}_B(B) = \GKdim B.$$
\end{remark}
%%%%%%%%%%%%%%%%%%%%%%%%%%%%%%%%%%%%%%%%%%%%%%%%%%%%%%%%%%%%%%
%%%%%%%%%%%%%%%%%%%%%%%%%%%%%%%%%%%%%%%%%%%%%%%%%%%%%%%%%%%%%%
Furthermore, in the commutative setting, the classical cohomological properties coincide with their Artin–Schelter analogues under the assumption of connectedness, grading, Noetherianity, and finite-dimensional graded components.
\smallskip
%%%%%%%%%%%%%%%%%%%%%%%%%%%%%%%%%%%%%%%%%%%%%%%%%%%%%%%%%%%%%%
%%%%%%%%%%%%%%%%%%%%%%%%%%%%%%%%%%%%%%%%%%%%%%%%%%%%%%%%%%%%%%
\subsection{Some cohomological properties}
%%%%%%%%%%%%%%%%%%%%%%%%%%%%%%%%%%%%%%%%%%%%%%%%%%%%%%%%%%%%%%
%%%%%%%%%%%%%%%%%%%%%%%%%%%%%%%%%%%%%%%%%%%%%%%%%%%%%%%%%%%%%%
It is easily illustrated via a simple example that the direct system defining the local cohomology may fail to stabilize.
\begin{example}
    Let $\K$ be a field  and take $A=\K[x]$ with $x$ degree $1$ and $\fm = A_{\geq 1} = xA$. 
    Fix $n\geq 1$. One can write the projective  resolution
    $$0 \to A(-n) \xrightarrow{\cdot x^n} A \to A/(x^n) \to 0$$
     where $(-)$ encodes the degree shift. 
     Applying $\underline\Hom_A(-,A)$ to the resolution, 
      $$0 \to \underline\Hom_A(A,A) \xrightarrow{\cdot x^n} \underline\Hom_A(A(-n),A)  \to 0$$
     yields 
    $$\underline\Ext_A^i(A/A_{\geq n},A) \cong \begin{cases} 0 & i=0,\\ (A/(x^n))(n) & i=1,\\ 0 & i\geq2, \end{cases}$$
    where $(A/(x^n))(n)$ is concentrated in degrees $-n,-n+1,\dots,-2,-1$.
    Taking the colimit, we get $$H^i_{\mathfrak{m}}(\K[x]) \cong \begin{cases} 0 & i=0,\\ \K[x,x^{-1}]/\K[x] & i=1,\\ 0 & i\geq2. \end{cases} $$
    Thus $$ H^1_{\fm}(\K[x])\neq \underline{\operatorname{Ext}}_A^1(A/A_{\geq n},A) $$ for any $n\geq1$.
\end{example}
%%%%%%%%%%%%%%%%%%%%%%%%%%%%%%%%%%%%%%%%%%%%%%%%%%%%%%%%%%%%%%
%%%%%%%%%%%%%%%%%%%%%%%%%%%%%%%%%%%%%%%%%%%%%%%%%%%%%%%%%%%%%%
Although the directed system (in $n$) may fail to stabilize as a whole, for a fixed cohomological degree and internal degree, the tail stabilizes under the $\chi$-condition \cite[Definition 3.7]{artin1994noncommutative}. This property, originally introduced to define noncommutative projective schemes, is quite handy as the stabilization allows the vanishing of the local cohomology characteristic of Artin--Schelter Cohen--Macaulayness to be detected, internal-degree-wise, on finite-stage graded $\Ext$-modules.%, which are finitely generated right modules in Noetherian rings.
%%%%%%%%%%%%%%%%%%%%%%%%%%%%%%%%%%%%%%%%%%%%%%%%%%%%%%%%%%%%%%
%%%%%%%%%%%%%%%%%%%%%%%%%%%%%%%%%%%%%%%%%%%%%%%%%%%%%%%%%%%%%%
\begin{remark}\label{ex::f.g.Ext}
    Let $C$ be a  finitely
    generated regular $\K$-algebra and
    let $A=\bigoplus_{i\in\N}A_i$
    be an affine, Noetherian, flat $\N$-graded $C$-algebra with $C= A_0\subseteq Z(A).$
    Assume $A$ satisfies the $\chi$-condition and for every $i\in \N$ define the systems $$E_n^i:=\underline\Ext_A^i(A/A_{\geq n},A)$$ for every $n\in \N$. 
    Under the current assumption, the following stabilization on the transition maps is achieved when bounding the internal degree $$(E_{n_{i,j}}^i)_{\ge j}\cong (E_n^i)_{\ge j}$$ for all $n>n_{i,j}$ for some $n_{i,j}\in \N$~\cite[ Proposition 3.5(1) \& 3.11(2)]{artin1994noncommutative}. We note that $E_n^i$ is a finitely generated $C$-module for all $i,n$:
    \begin{itemize}
    \item $E_n^i$ is bounded (internal-degree-wise)~\cite[Definition 3.2, Corollary 3.6, 
    Proposition 3.8(1)]{artin1994noncommutative}, meaning $(E_n^i)_j=0$ for $j\gg0$ and $j\ll0$ and
    \item $E_n^i$ is a finite $A$-module since $A$ is right Noetherian and $A,A/A_{\geq n}$ are finite A-modules \cite[Proposition 3.1(4)]{artin1994noncommutative}. Since $A_j$ is a finite $C$-module for all $j\in \Z$, $(E_n^i)_j$ is a finite $C$-module for all $j\in \Z$.
    \end{itemize}
    It follows that $(H_\fm^i(A))_{\ge j}$ is itself finitely generated over $C$.
     % (see \autoref{sec::going-up}).
\end{remark}
%%%%%%%%%%%%%%%%%%%%%%%%%%%%%%%%%%%%%%%%%%%%%%%%%%%%%%%%%%%%%%
%%%%%%%%%%%%%%%%%%%%%%%%%%%%%%%%%%%%%%%%%%%%%%%%%%%%%%%%%%%%%%
When stabilization does not occur, it is often convenient %and sufficient 
to observe when internal components of each cohomological degree of the local cohomology of $A$, viewed as a module over itself, %i.e. $H_^i\fm(A)$, where $\fm= A_{\geq 1}$ and $i\in \N$,
are finitely generated over $A_0$. Motivated by this observation, we introduce the following relaxation of the $\chi$-condition of Artin and Zhang %~\cite[Definition 3.7]{artin1994noncommutative}
to support a variant of \autoref{introthm::genericity-AS} (see~\autoref{lem::genAS-CM} (1.b)).
%%%%%%%%%%%%%%%%%%%%%%%%%%%%%%%%%%%%%%%%%%%%%%%%%%%%%%%%%%%%%%
%%%%%%%%%%%%%%%%%%%%%%%%%%%%%%%%%%%%%%%%%%%%%%%%%%%%%%%%%%%%%%
\begin{definition}\label{def::hat-chi}
    Let $A$ be a Noetherian $\N$-graded affine algebra with $\fm=A_{\geq1}$ and let $M$ be a finitely
    generated left graded $A$-module. Suppose every $A_j$ is a finite $A_0$-module.
    For $i\in\N$, we say that $A$ satisfies $\widehat\chi_i(M)$-condition  if
    $
    (H_{\fm}^i(M))_j
    $
    is a finitely generated $A_0$-module for every $j\in\Z$.
    We omit the $i$ if it holds for all $i$. We say that $A$ satisfies the $\widehat\chi$-condition if the  previous condition holds for all finitely generated $A$-modules.
\end{definition}
%%%%%%%%%%%%%%%%%%%%%%%%%%%%%%%%%%%%%%%%%%%%%%%%%%%%%%%%%%%%%%
%%%%%%%%%%%%%%%%%%%%%%%%%%%%%%%%%%%%%%%%%%%%%%%%%%%%%%%%%%%%%%
When $C = \K$, and the modules $(H_{\fm}^i(A))_{\ge j}$ are infinite-dimensional whereas each fixed internal degree component is finite-dimensional, then $A$ does not satisfy the ordinary $\chi$-condition but does satisfy the  internal-degree-wise condition described above.
Some known examples of Noetherian $\N$-graded algebras for which the $\chi$-condition fails, such as the idealizer construction (for example, \cite[Theorem 2.3]{stafford1994examples}), appear to satisfy $\widehat{\chi}$ whenever they are affine $\N$-graded $C$-algebras that are flat over a commutative $\K$-algebra $C$. 
Importantly for the structure of \autoref{introthm::genericity-AS}, $\widehat\chi$ descends to specializations.
%%%%%%%%%%%%%%%%%%%%%%%%%%%%%%%%%%%%%%%%%%%%%%%%%%%%%%%%%%%%%%
%%%%%%%%%%%%%%%%%%%%%%%%%%%%%%%%%%%%%%%%%%%%%%%%%%%%%%%%%%%%%%
\begin{proposition}\label{prop::descend_hat_chi}
    Let $C$ be a commutative ring and let
    $
    A=\bigoplus_{n\in\N}A_n
    $
    be a flat affine $\N$-graded $C$-algebra with
    $C\subseteq A_0\cap Z(A)$. If $A$ satisfies the
    $\widehat{\chi}$-condition, then $A\otimes_C C/\fq$ satisfies the
    $\widehat{\chi}$-condition for every ideal $\fq\subseteq C$.
\end{proposition}
%%%%%%%%%%%%%%%%%%%%%%%%%%%%%%%%%%%%%%%%%%%%%%%%%%%%%%%%%%%%%%
%%%%%%%%%%%%%%%%%%%%%%%%%%%%%%%%%%%%%%%%%%%%%%%%%%%%%%%%%%%%%%
\begin{proof}%got assitance to find reference= verify (5 aout)
    Write $A(\fq)=A\otimes_C C/\fq $ and let $M$ be a finitely generated graded left ${A(\fq)}$-module, viewed as a finitely generated $A$-module through the quotient map $A\twoheadrightarrow {A(\fq)}$. Since $A$ is $C$-flat, $A/A_{\geq n}$ is a flat $C$-module and $$ \underline\Tor_q^A(A(\fq),A/A_{\geq n}) \cong \underline\Tor_q^C(C/\fq,A/A_{\geq n})=0 \qquad(q>0)\qquad \text{\cite[Corollary 10.61]{rotman2009introduction}}. $$
    
    Therefore, the Cartan–Eilenberg change-of-rings spectral sequence~\cite[Theorem 10.62 \& 10.74]{rotman2009introduction}  
    $$ \underline{\Ext}_{A(\fq)}^p \left(\underline\Tor_q^A(A(\fq),A/A_{\geq n}),M\right) \Longrightarrow \underline{\Ext}_A^{p+q}(A/A_{\geq n},M) $$  converges (for all $n\in \N$) to the natural graded isomorphisms $$ \underline{\Ext}_{A(\fq)}^i \left(A(\fq)/(A(\fq))_{\geq n},M\right) \cong \underline{\Ext}_A^i(A/A_{\geq n},M). $$  
    The result then follows from taking the filtered colimit $\varinjlim_n$ and extracting a graded component. 
    %additionnal details were suggested to be added by assistance for clarity
    Since the $A$-module structure on $M$ factors through
    $A(\fq)=A\otimes_C C/\fq$, the ideal $\fq$ annihilates $M$ and therefore
    annihilates each $\underline{\Ext}_A^i(A/A_{\geq n},M)$. It consequently
    annihilates their filtered colimit and each of its graded components.
    Hence, the $A_0$-action on these components factors through
    $$
    A_0/\fq A_0\cong (A(\fq))_0.
    $$
    Thus, finite generation over $A_0$ implies finite generation over
    $(A(\fq))_0$.
\end{proof}
In particular, the property descends to every fibre.\medskip

%%%%%%%%%%%%%%%%%%%%%%%%%%%%%%%%%%%%%%%%%%%%%%%%%%%%%%%%%%%%%%
%%%%%%%%%%%%%%%%%%%%%%%%%%%%%%%%%%%%%%%%%%%%%%%%%%%%%%%%%%%%%%
Finally, under suitable conditions, the local cohomology of modules over two algebras can be related; in particular, this holds when one algebra is finitely generated as a module over the other.
%%%%%%%%%%%%%%%%%%%%%%%%%%%%%%%%%%%%%%%%%%%%%%%%%%%%%%%%%%%%%%
%%%%%%%%%%%%%%%%%%%%%%%%%%%%%%%%%%%%%%%%%%%%%%%%%%%%%%%%%%%%%%
\begin{theorem}[{\cite[Theorem 8.3]{artin1994noncommutative}~\cite[Lemma 1.7]{kirkman2009gorenstein}}]\label{theorem::fg_local_cohomology}
    If $A$ and $B$ ($B\subseteq A$) are Noetherian locally finite $\N$-graded algebras, with $\fm_A = A_{\geq1}$ and $\fm_B  = B_{\geq1}$, and $A_B$ and ${}_BA$ are finitely generated as $B$-modules, then $H_{\fm_A}^\bullet(M) \cong H_{\fm_B}^\bullet(M)$ for all $M\in \Mod_{f.g.}(A)$. 
\end{theorem} 
%%%%%%%%%%%%%%%%%%%%%%%%%%%%%%%%%%%%%%%%%%%%%%%%%%%%%%%%%%%%%%
%%%%%%%%%%%%%%%%%%%%%%%%%%%%%%%%%%%%%%%%%%%%%%%%%%%%%%%%%%%%%%

\section{Prélude : Observations on \texorpdfstring{$\Ext$}{Ext} }\label{sec::preambule}
This section reviews standard observations that provide the scaffolding for the proofs of the main theorems. Because Cohen--Macaulay and Artin--Schelter Cohen--Macaulay are cohomological properties, spectral sequences serve as a cornerstone in the proofs of~\autoref{thm::intro_Hochster-commutative-deformation}. In particular, the arguments rely heavily on base change for the $\Ext$ functor and the following observation, which facilitates the translation of properties between a flat family and its specialization. Recall that if an algebra $A$ is flat over a Gorenstein ring $C$, the $\Ext$ functor over $A$ and $C$ for different modules can be directly related.
%%%%%%%%%%%%%%%%%%%%%%%%%%%%%%%%%%%%%%%%%%%%%%%%%%%%%%%%%%%%%%
%%%%%%%%%%%%%%%%%%%%%%%%%%%%%%%%%%%%%%%%%%%%%%%%%%%%%%%%%%%%%%
\begin{proposition}[Flat base change of $\Ext$]\label{prop::regular_seq_ext_fibre}
    Let $C$ be a 
    finitely generated commutative Gorenstein $\K$-algebra
    and let $A$ be a flat 
    $C$-algebra ($C\subseteq Z(A)$). If $\fq\subseteq C$ is a maximal ideal, then $$\Ext_A^i(A\otimes_CC/\fq,A)\cong \begin{cases}
    A\otimes_CC/\fq &\text{if } i= \operatorname{ht}(\fq)\\
    0 &\text{if } i\neq \operatorname{ht}(\fq),
    \end{cases}$$
    where $\operatorname{ht}(\fq)$ is the height of $\fq$.
    
    Alternatively, if $\fq\subseteq C$ is an ideal generated by a regular sequence $f_1,\dots, f_s$
    (not necessarily maximal), then $$\Ext_A^i(A\otimes_CC/\fq,A)\cong \begin{cases}
    A\otimes_CC/\fq &\text{if } i= s\\
    0 &\text{if } i\neq s.
    \end{cases}$$
    %example: R = k[x]\times k[t_1,t_2]
    % $${\text{Ext}^n_R(R/(x,1),\ R) \cong \begin{cases} 0 & n = 0 \\ k & n = 1 \\ 0 & n \geq 2 \end{cases}}$$
    %
    % $$\text{Ext}^1_R(R/(x,t_1), R) \cong R/(x,t_1)$$
\end{proposition}
%%%%%%%%%%%%%%%%%%%%%%%%%%%%%%%%%%%%%%%%%%%%%%%%%%%%%%%%%%%%%%
\begin{proof} 
    Let $$s = \begin{cases} \operatorname{ht}(\fq)&\text{if $\fq$ is maximal},\\
    \text{the length of the regular sequence generating $\fq$}&\text{otherwise.}
    \end{cases}$$
    Since $C$ is commutative and Gorenstein
    $$\Ext_C^i(C/\fq,C)\cong \begin{cases}
    C/\fq ,&\text{if } i= s,\\
    0 &\text{otherwise}\\
    \end{cases}\qquad\text{~\cite{bruns1998cohen}.}$$  
    Choose a $C$-free resolution $F_\bullet \to C/\fq$ \footnote{In the alternative case, since the $f_i$ form a regular sequence, one may let $F_\bullet$  be the Koszul complex.}  
    $$\begin{tikzcd}
    \dots \arrow[r,"d_2"] & F_1 \arrow[r,"d_1"] & F_0 \arrow[r,"d_0"]  & C/\fq\arrow[r]&0 .
    \end{tikzcd}$$
    where the $F_i$ are of finite rank~\cite[Tag 00LO]{stacks-project}.  Because $A$ is flat over $C$, $A\otimes_C F_\bullet$ is a (left) free $A$-resolution of $A\otimes_C C/\fq$. The rest then follows by Künneth homology spectral sequence~\cite[Theorem 10.90]{rotman2009introduction}.
    \ifThesis
    %(this free resolution is of finite lenght $d=\GKdim C$). 
    The $\Hom_C(-,C)$ functor on $F_\bullet$ results in the following complex
    $$\begin{tikzcd}
    0\arrow[r] &\Hom_C(F_0,C)\arrow[r] \Hom_C(F_1,C)\arrow[r] &&\Hom_C(F_2,C)\arrow[r] &\dots\arrow[r] &{}
    \end{tikzcd}$$
    %&\Hom_C(F_s,C)\arrow[r]& 0
    which, by the identification $\Hom_C(F_i,C)\cong F_i$, is equivalent to
    $$\begin{tikzcd}
    0\arrow[r] &F_0\arrow[r,"d_1^*"] &F_1\arrow[r,"d_2^*"]
    &F_2\arrow[r,"d_3^*"] &\dots
    \end{tikzcd}$$
    and where $\Ext_C^i(C/\fq,C) = H^i(\Hom(F_\bullet,C))  = \frac{\ker d_i^*}{im d_{i-1}^*}$. By flatness of the functor $A\otimes_C-$ 
    $$\begin{tikzcd}
    
    \dots \arrow[r] & A\otimes_CF_1\otimes_C A \arrow[r] & A\otimes_CF_0 \arrow[r] &A\otimes_CC/\fq\arrow[r]&0
    \end{tikzcd}$$
    is exact and thus $A \otimes_C F_\bullet $ is an $A$-free resolution\footnote{$A\otimes_
    CC^n \cong A^n$} of $A\otimes_CC/\fq$. Using $\Hom_A(-,A)$ on $A\otimes_C F_\bullet$ results in the complex
    $$
    0\xrightarrow[]{} \Hom_A(A\otimes_C F_0,A)\xrightarrow[]{} \Hom_A(A\otimes _CF_1,A)\xrightarrow[]{} \dots
    $$
    which is quasi-isomorphic to
    $$\begin{tikzcd}
    0\arrow[r] & A\otimes_CF_0\arrow[r,"1\otimes_C d_1^*"]&A\otimes_CF_1\arrow[r,"1\otimes_C d_2^*"] &\dots,
    \end{tikzcd}$$
    {\color{black}where $\frac{\ker 1\otimes_C d_i^*}{\im \ 1\otimes_C d_{i-1}^*} = A\otimes_C\frac{\ker d_i^*}{\im \ d_{i-1}^*}$ and thus $ \Ext^i_A(A\otimes_CC/\fq,A) =  A\otimes_C \Ext_C^i(C/\fq,C)  $\footnote{Sanity check: $0\to \im d_{i-1} \to \ker d_{i} \to \ker d_{i}/\im d_{i-1}\to 0 $ is exact so $$0\to A\otimes_C \im d_{i-1} \to A\otimes_C \ker d_{i} \to A\otimes_C \ker d_{i}/\im d_{i-1}\to 0 $$ and thus $ A\otimes_C\frac{\ker d_i^*}{\im \ d_{i-1}^*} = \frac{A\otimes_C\ker d_i^*}{A\otimes_C \im \ d_{i-1}^*} $ }.}
    \fi
\end{proof}
As a direct consequence of the previous proposition, we may relate by a simple shift the grade number of $A\otimes_C C/\fq$-modules to that of $A$-modules.
%%%%%%%%%%%%%%%%%%%%%%%%%%%%%%%%%%%%%%%%%%%%%%%%%%%%%%%%%%%%%%
%%%%%%%%%%%%%%%%%%%%%%%%%%%%%%%%%%%%%%%%%%%%%%%%%%%%%%%%%%%%%%
\begin{proposition}\label{prop::main_spectral_sequence2}
    Let $A,C$ be as defined in
    \autoref{prop::regular_seq_ext_fibre}. For any
    $\fq\subseteq C$ maximal and $M$ a
    (left) $A\otimes_C C/\fq$-module, we have
    $$
    \Ext_A^\bullet(M,A)[\operatorname{ht}(\fq)]
    \cong
    \Ext_{A\otimes_C C/\fq}^\bullet
    (M,A\otimes_C C/\fq)
    $$
    where $[-]$ denotes the cohomological degree shift\footnote{$(X[s])^i=X^{i+s}$}.
    Alternatively, if $\fq$ is generated by a regular sequence
    $f_1,\dots,f_s$ but not necessarily maximal, we may replace
    $\operatorname{ht}(\fq)$ by $s$.
\end{proposition}
%%%%%%%%%%%%%%%%%%%%%%%%%%%%%%%%%%%%%%%%%%%%%%%%%%%%%%%%%%%%%%
%%%%%%%%%%%%%%%%%%%%%%%%%%%%%%%%%%%%%%%%%%%%%%%%%%%%%%%%%%%%%%
\begin{proof}
    The surjection $A\twoheadrightarrow A(\fq)$ gives rise to the Cartan--Eilenberg change-of-rings spectral sequence
    \begin{equation}\label{eq::base_change_ext_Q_regular}
    E_2^{p,q}:=\Ext_{A\otimes_CC/\fq}^p(M,\Ext_A^q(A\otimes_C C/\fq,A))\implies \Ext_{A}^{p+q}(M,A).
    \end{equation}
    Thanks to \autoref{prop::regular_seq_ext_fibre}, we know $\Ext_A^q(A\otimes_C C/\fq,A)=0$  for $q\neq \operatorname{ht}(\fq)$ (\textit{alt.} $q\neq s$) 
    and thus the spectral sequence  \eqref{eq::base_change_ext_Q_regular} collapses to $0$ %to %$0 \implies \Ext_{A}^{p+q}(M,A) $ 
    when $p+q<\operatorname{ht}(\fq)$ (\textit{alt.} $p+q<s$) and may otherwise be simplified to 
    $$\Ext_{A\otimes_CC/\fq}^p(M,A\otimes_C C/\fq)\cong \Ext_{A}^{p+\operatorname{ht}(\fq)}(M,A).$$
    (\textit{alt.} $\Ext_{A\otimes_CC/\fq}^p(M,A\otimes_C C/\fq)\cong \Ext_{A}^{p+s}(M,A).$)
\end{proof}
%%%%%%%%%%%%%%%%%%%%%%%%%%%%%%%%%%%%%%%%%%%%%%%%%%%%%%%%%%%%%%
%%%%%%%%%%%%%%%%%%%%%%%%%%%%%%%%%%%%%%%%%%%%%%%%%%%%%%%%%%%%%%
The analogous result for right modules follows by passing
to opposite rings.\medskip

%%%%%%%%%%%%%%%%%%%%%%%%%%%%%%%%%%%%%%%%%%%%%%%%%%%%%%%%%%%%%%
In preparation for the discussion of Artin--Schelter Cohen--Macaulay algebras, we focus on cases where $C$ denotes an affine commutative $\K$-algebra, and  $A=\bigoplus_{i\in\N}A_i$ is an affine $\N$-graded $C$-algebra, where $C= A_0\subseteq Z(A)$.
We consider graded truncations $A/A_{\geq n}\cong \bigoplus_{i< n}A_i$ for $n\in\N$, viewed as (left) graded $A$-modules.
In particular, we are interested in the case where  $A$ is flat as a $C$-module. Since each graded component $A_i$  is a direct summand of $A$, it follows that $A_i$, $A_{\geq n}$, and $A/A_{\geq n} = \bigoplus_{i=0}^{n-1} A_i$ are also flat $C$-modules.

This next preparatory result is useful for establishing a criterion to determine when the $\Ext$ groups used to define the local cohomology of $A$ are $C$-torsion, thereby charting a path to demonstrate that certain specializations of $A$ (\textit{i.e.}, $A\otimes_C C/\fq$ for some ideal $\fq\subseteq C$) are Artin--Schelter Cohen--Macaulay.
%%%%%%%%%%%%%%%%%%%%%%%%%%%%%%%%%%%%%%%%%%%%%%%%%%%%%%%%%%%%%%
%%%%%%%%%%%%%%%%%%%%%%%%%%%%%%%%%%%%%%%%%%%%%%%%%%%%%%%%%%%%%%
\begin{proposition}\label{prop:koszul_and_flatness}
    Let $C$ be a  commutative $\K$-algebra, let $A$ be a Noetherian,
    affine $C$-algebra with $C\subseteq Z(A)$, and let $M$ be a (left) $A$-module that is flat over $C$. If $f\in C$ is a nonzero-divisor, then the following statements hold.

    \begin{enumerate} \item For any fixed $i \in \N$, if $\Ext^{i+1}_A(M \otimes_C C/(f), A) = 0$, then $$\Ext^i_A(M, A) = (f)\Ext^i_A(M, A).$$ 
    \item For any fixed $i \in \N$, if $f$ is regular on  $\Ext_A^{i+1}(M,A)$, 
    then $$ \Ext_A^{i+1}(M\otimes_C C/(f),A) \cong \Ext_A^{i}(M,A)\otimes_C C/(f).$$

    \item If $j_A(M)=d$, then
    $$j_A(M \otimes_C C/(f)) \geq d$$ and if $f$ is regular on $\Ext^d_A(M,A)$, then
    $$j_A(M \otimes_C C/(f)) \geq d+1.$$
    If $f$ is further regular on $\Ext^{d+1}_A(M,A)$ or $\Ext^{d+1}_A(M,A)=0$,  then $$\Ext^{d+1}_A(M \otimes_C C/(f),A) \cong \Ext^{d}_A(M,A) 
    \otimes_C C/(f). $$
    \item If there exists $d \in \N$ such that $\Ext^i_A(M,A)=0$ for all $i\neq d$, then
    $$\Ext^i_A(M \otimes_C C/(f),A) = 0$$
     for all $i\notin\{d,d+1\}$. If $f$ is regular on $\Ext^d_A(M,A)$,  then $$\Ext^\bullet_A(M \otimes_C C/(f),A)$$ is concentrated in degree $d+1$ with    $$\Ext^{d+1}_A(M \otimes_C C/(f),A) \cong \Ext^{d}_A(M,A) \otimes_C C/(f). $$
    \end{enumerate}
    
    If additionally $A = \bigoplus_{n \in \N} A_n$ is a Noetherian, $\N$-graded affine $C$-algebra $(C=A_0\subseteq Z(A))$, and $M$ is further a finitely generated $\N$-graded left $A$-module, then:
    
    \begin{enumerate}[resume]
    \item For a fixed $i \in \N$ and $j\in \Z$, if
    $$(\underline\Ext^i_A(M,A))_j = (f)(\underline\Ext^i_A(M,A))_j$$
    then $f$ is regular on $(\underline\Ext^i_A(M,A))_j$. In particular, the multiplication map $$(\underline\Ext^i_A(M,A))_j \xrightarrow[]{\cdot f}(\underline\Ext^i_A(M,A))_j$$ is an isomorphism of $C$-modules. 
    Moreover, if $C$ is local with 
    $f\not \in C^\times$, then $\underline\Ext^i_A(M,A)_j=0$.
 \end{enumerate}
\end{proposition}
%%%%%%%%%%%%%%%%%%%%%%%%%%%%%%%%%%%%%%%%%%%%%%%%%%%%%%%%%%%%%%
%%%%%%%%%%%%%%%%%%%%%%%%%%%%%%%%%%%%%%%%%%%%%%%%%%%%%%%%%%%%%%
\begin{proof}
    Define $\bar M=M\otimes_C  C/(f)$. Since $f$ is a nonzero-divisor in $C$ and $M$ is flat over $C$, $\bar M$ is flat over $C/(f)$. Consider the short exact sequence 
    $$0\to M\xrightarrow{\cdot f}M\to \bar M\to 0$$
    which induces the long exact sequence \begin{equation}\label{eq::long_exact_regular_element}
        \dots \to\Ext_A^i(\bar M,A) \to \Ext_A^i(M,A)\xrightarrow{\cdot f}\Ext_A^i(M,A)\xrightarrow{\delta_i} \Ext_A^{i+1}(\bar M,A)\to\dots
    \end{equation}
    
    By exactness, it follows that  $\Ext_A^i(M,A)=(f)\Ext_A^i(M,A)$ when $\Ext_A^{i+1}(\bar M,A)=0$, proving (1). \\
    
    If $f$ is regular on $\Ext_A^{i+1}(M,A)$, then the multiplication map by $f$ on $\Ext^{i+1}(M)$ is injective, so $\Ext^{i+1}(\bar M)\to\Ext^{i+1}(M)$ is the zero-map. By exactness it follows that $$\Ext_A^{i+1}(\bar M,A)\cong\Ext_A^{i}( M,A)/(f)\Ext_A^{i}( M,A),$$ proving (2).\\

    For (3) and (4), \eqref{eq::long_exact_regular_element} collapses on some interval. The special case assertions then hinge on
    \begin{align*}
    0 &\to \Ext_A^d(\bar M,A)
       \to \Ext_A^d(M,A)
       \xrightarrow{\cdot f}\Ext_A^d(M,A) \\
      &\to \Ext_A^{d+1}(\bar M,A)
       \to \Ext_A^{d+1}(M,A)
       \xrightarrow{\cdot f}\Ext_A^{d+1}(M,A)
       \to \cdots 
    \end{align*}
    and follow directly by exactness.\\ 
    
    Finally, suppose $A$ is Noetherian $\N$-graded and affine over $C$ with $A_0=C$. If $M$ is finitely generated $\N$-graded, then $\underline\Ext_A^i(M,A)$ is a finitely generated graded right $A$-module~\cite[Proposition 3.1 (4)]{artin1994noncommutative}. Because $A$ is affine over $C$, finiteness of  $\underline\Ext_A^i(M,A)$  over $A$ implies finiteness of the internal degree component $(\underline\Ext_A^i(M,A))_j$ over $C$ for all $j\in \Z$.  
    Fix $j\in \Z$. 
    Since $(\underline\Ext_A^i(M,A))_j$ is a finitely generated $C$-module, it is Hopfian.
    Consequently, surjectivity of multiplication by $f$, \textit{i.e.} $(\underline\Ext_A^i(M,A))_j= (f)(\underline\Ext_A^i(M,A))_j,$ implies that   \begin{equation}\label{eq::iso_by_hopfian}
    (\underline\Ext_A^i(M,A))_j\xrightarrow{\cdot f}(\underline\Ext_A^i(M,A))_j
    \end{equation} is an isomorphism. 
    Therefore, if $C$ is local and $f\notin C^\times$, then Nakayama's Lemma  asserts $(\underline\Ext_A^i(M,A))_j = 0$.
\end{proof}
The analogous result holds for right modules by passing to opposite rings.\\

This previous proposition supports the observation that $\Ext$ sometimes commutes with base change.
%%%%%%%%%%%%%%%%%%%%%%%%%%%%%%%%%%%%%%%%%%%%%%%%%%%%%%%%%%%%%%
%%%%%%%%%%%%%%%%%%%%%%%%%%%%%%%%%%%%%%%%%%%%%%%%%%%%%%%%%%%%%%
\begin{proposition}\label{prop::induction-Ext-commute-base-change} 
    Let $n\in \N$ and let $C$ be a commutative $\K$-algebra, let $A$ be a flat Noetherian,
    affine $\N$-graded $C$-algebra with $C=A_0\subseteq Z(A)$. Let $g_1,\dots,g_s$ be a regular sequence in $C$ and set 
    %    $$C^{(r)} = C/(g_1,\dots,g_r) \qquad\text{with} \qquad C^{(0)}=C$$
    %and 
    $$A^{(r)} = A\otimes_{C} C/(g_1,\dots,g_r) \qquad\text{with} \qquad A^{(0)}=A.$$ Suppose there exists a bound $b\in \N$ such that for all $i\leq b$ either
    \begin{itemize}
    \item[\textbf{C1}] $\underline\Ext_{A}^{i}(A/A_{\geq n},A)=0$ or
    \item[\textbf{C2}] $g_1,\dots, g_s$ is a regular sequence on $\underline\Ext_{A}^{i}(A/A_{\geq n},A)$.
    \end{itemize}
    Then
    \begin{equation}\label{eq::base_change_commute}
    \underline\Ext_{A^{(s)}}^{i}(A^{(s)}/(A^{(s)})_{\geq n},A^{(s)}) \cong \underline\Ext_{A}^{i}(A/A_{\geq n},A)\otimes_{C} C/(g_1,\dots, g_s)
    \end{equation}
    for all $i\leq b-s$.
    If \textbf{C1} or \textbf{C2} holds for every $i\in\N$, then \eqref{eq::base_change_commute} holds for all $i\in\N$.
\end{proposition}
%%%%%%%%%%%%%%%%%%%%%%%%%%%%%%%%%%%%%%%%%%%%%%%%%%%%%%%%%%%%%%
%%%%%%%%%%%%%%%%%%%%%%%%%%%%%%%%%%%%%%%%%%%%%%%%%%%%%%%%%%%%%%
\begin{proof}
    We proceed by induction on $r$ to obtain a base-change isomorphism for the modules under consideration. From $r=1$ 
    to $r=s$:
    \begin{itemize}
    \item By \autoref{prop:koszul_and_flatness} (2) and regularity of $g_r$ on $\underline\Ext^{i+1}_{A^{(r-1)}}(A^{(r-1)}/(A^{(r-1)})_{\geq n}, A^{(r-1)})$, it follows that
    $$
    \underline\Ext_{A^{(r-1)}}^{i+1} (  A^{(r)}/(A^{(r)})_{\geq n}, A^{(r-1)} ) \cong \underline\Ext_{A}^{i}(A/A_{\geq n},A)\otimes_{C} C/(g_1,\dots, g_r)
    $$
    for $i\leq b-r$.
    
    \item By \autoref{prop::main_spectral_sequence2},
    $$
    \underline\Ext_{A^{(r)}}^i(A^{(r)}/(A^{(r)})_{\geq n},A^{(r)})
    \cong
    \underline\Ext_{A^{(r-1)}}^{i+1}
        (A^{(r)}/(A^{(r)})_{\geq n},A^{(r-1)}).
    $$
    Consequently,
    $$
    \underline\Ext_{A^{(r)}}^i(A^{(r)}/(A^{(r)})_{\geq n},A^{(r)})
    \cong \underline\Ext_{A}^{i}(A/A_{\geq n},A)\otimes_{C} C/(g_1,\dots, g_r)
    $$
    for $i\leq b-r $.
    \end{itemize}
    Hence, the claim holds for $i\le b-s$ when $r$ reaches $s$.\\
    
    If \textbf{C1} or \textbf{C2} holds for every $i$, the isomorphism holds for all $i$ without restriction.
\end{proof}
%%%%%%%%%%%%%%%%%%%%%%%%%%%%%%%%%%%%%%%%%%%%%%%%%%%%%%%%%%%%%%
%%%%%%%%%%%%%%%%%%%%%%%%%%%%%%%%%%%%%%%%%%%%%%%%%%%%%%%%%%%%%%
When $A$ is $\N$-graded, we also note that \autoref{prop:koszul_and_flatness} (1)--(4) 
behaves well with 
colimits.
%%%%%%%%%%%%%%%%%%%%%%%%%%%%%%%%%%%%%%%%%%%%%%%%%%%%%%%%%%%%%%
%%%%%%%%%%%%%%%%%%%%%%%%%%%%%%%%%%%%%%%%%%%%%%%%%%%%%%%%%%%%%%
\begin{remark}\label{rem::colimit}
    Let $A$ be a flat affine $\N$-graded Noetherian $C$-algebra $(C= A_0\subseteq Z(A))$ and define $\fm = A_{\geq 1}$. Suppose 
    $f\in C$ is a nonzero-divisor. For each $n \in \N$, the module 
    $M=A/A_{\geq n}$ fits into a short exact sequence
    $$0 \to A/A_{\geq n} \xrightarrow{\cdot f} A/A_{\geq n} \to A/A_{\geq n} 
    \otimes_C C/(f) \to 0,$$
    which gives rise to the long exact sequence
    $$\cdots \to\underline\Ext^{i}_A((A/A_{\geq n})\otimes_C C/(f), A) \to \underline\Ext^{i}_A(A/A_{\geq n}, A) \xrightarrow{\cdot f} \underline\Ext^{i}_A(A/A_{\geq n}, A) \xrightarrow{\delta_i} 
    \cdots$$
    The quotient maps $ A/A_{\geq n+1}\longrightarrow A/A_{\geq n} $ make the long exact sequences for finite $n$ compatible, so they form a directed system after applying the contravariant $\Ext$ functor.
    Since filtered colimits are exact, passing to 
    $\varinjlim_n$ yields a long exact sequence with the local cohomology of $A$
     $$\cdots \to\varinjlim_n\underline\Ext^{i}_A((A/A_{\geq n})\otimes_C C/(f), A) \to H_\fm^i(A) \xrightarrow{\cdot f} H_\fm^i(A)\xrightarrow{} 
    \cdots,$$
    giving an analogue of~\eqref{eq::long_exact_regular_element}. 
    %Consequently, analogues of \autoref{prop:koszul_and_flatness}(1)--(4) hold after passing to filtered colimits.
    Consequently, \autoref{prop:koszul_and_flatness} (1)--(4) 
    remain valid upon replacing:
    \begin{itemize}
        \item each occurrence of $\Ext^{i+k}_A(M, A)$ by 
        $(H^k_{\fm}(A)) = (\varinjlim_{n}\underline\Ext^{i+k}_A(A/A_{\geq n}, A)),$  for  $k\in \{0,1\}$, and
        \item each occurrence of $\Ext^{i+k}_A(M \otimes_C C/(f), A)$ 
        by $(\varinjlim_{n} \underline\Ext^{i+k}_A((A/A_{\geq n} )\otimes_C C/(f), A))$, for  $k\in \{0,1\}$,
        \item each occurrence of $j_A(M)$ and $j_A(M\otimes_C C/(f)) $ by $\inf\{i\mid  H_\fm^i(A)\neq 0\}$ and $\inf\{i\mid  \varinjlim_n\underline\Ext_A^i((A/A_{\geq n} )\otimes_C C/(f),A)\neq 0\}$ respectively.
    \end{itemize}
\end{remark}
%%%%%%%%%%%%%%%%%%%%%%%%%%%%%%%%%%%%%%%%%%%%%%%%%%%%%%%%%%%%%%
%%%%%%%%%%%%%%%%%%%%%%%%%%%%%%%%%%%%%%%%%%%%%%%%%%%%%%%%%%%%%%
\section{Residual Loci of Artin--Schelter properties}\label{sec::genericity-CM}
In this section, we study flat algebras $(A)$ over a commutative ring $(C)$ and show that the Artin--Schelter Cohen--Macaulay property is very general.
First, we show that if $A$ is (AS or GK) Cohen--Macaulay, the property descends to specializations induced by an ideal generated by a regular sequence of $C$. We call this process  \textit{going down}. Next, for families of graded rings, we show that if one specialization $A\otimes_C C/\fq$ (with $\fq\subseteq C$ generated by a regular sequence) is AS Cohen--Macaulay, then certain key $\Ext$ groups acquire torsion. When $C$ is a polynomial ring over an uncountable algebraically closed field and $A$ satisfies the $\widehat{\chi}$ condition, it follows that AS Cohen--Macaulay holds for very general specializations of $A$ induced by a maximal ideal in $C$, \textit{i.e.}, $A\otimes_C C/\fp$ for some maximal ideal $\fp\subseteq C$ generated by a regular sequence. We refer to this as \textit{going up}.
%%%%%%%%%%%%%%%%%%%%%%%%%%%%%%%%%%%%%%%%%%%%%%%%%%%%%%%%%%%%%%
%%%%%%%%%%%%%%%%%%%%%%%%%%%%%%%%%%%%%%%%%%%%%%%%%%%%%%%%%%%%%%
$$\begin{tikzcd}
& A \arrow[ldd, "specializations" 
] \arrow[rdd] \arrow[rdd, "going\ down", bend left, shift left=3] &                  \\\\
A\otimes_C C/\fq \arrow[ruu, "going\ up", bend left, shift left=3] & & A\otimes_C C/\fp
\end{tikzcd}$$
%%%%%%%%%%%%%%%%%%%%%%%%%%%%%%%%%%%%%%%%%%%%%%%%%%%%%%%%%%%%%%
%%%%%%%%%%%%%%%%%%%%%%%%%%%%%%%%%%%%%%%%%%%%%%%%%%%%%%%%%%%%%%
\subsection{Going down}
In this section, we do not assume $A$ is connected. We write $A$ is Artin--Schelter Cohen--Macaulay when the local cohomology of $A$, viewed as a module over itself, is concentrated in one degree, even when $A$ is neither connected nor locally finite.\medskip

We now prove that if $A$ is AS Cohen--Macaulay (\textit{resp.} GK--Cohen--Macaulay), then specializations of $A$ are also AS Cohen--Macaulay (\textit{resp.} GK--Cohen--Macaulay).
%%%%%%%%%%%%%%%%%%%%%%%%%%%%%%%%%%%%%%%%%%%%%%%%%%%%%%%%%%%%%%
%%%%%%%%%%%%%%%%%%%%%%%%%%%%%%%%%%%%%%%%%%%%%%%%%%%%%%%%%%%%%%
\begin{proposition}[AS-CM: going down]
\label{prop::CM-flat-family-CM-fibre}
    Let $\K$ be a field and $C$ a 
    commutative $\K$-algebra. Consider an  $\mathbb{N}$-graded, affine, Noetherian, and flat $C$-algebra
    $$
    A=\bigoplus_{i\in\mathbb{N}}A_i, \qquad \fm=A_{\geq 1},
    $$
    where $C= A_0\subseteq Z(A).$
    Assume that $A$ is Artin--Schelter
    Cohen--Macaulay, with $H^\bullet_{\fm}(A)$ and $H^\bullet_{\fm^{\mathrm{op}}}(A^{\mathrm{op}})$ concentrated in cohomological degree $d$. 
    If $\fq=(f_1,\ldots,f_s)\subseteq C$ is generated by a sequence that is
    regular in $C$ and on $H^d_{\fm}(A)$ and $H^d_{\fm^{op}}(A^{\mathrm{op}})$, then the specialization $A\otimes_C(C/\fq)$
    is left Artin--Schelter Cohen--Macaulay. 
\end{proposition}
%%%%%%%%%%%%%%%%%%%%%%%%%%%%%%%%%%%%%%%%%%%%%%%%%%%%%%%%%%%%%%
%%%%%%%%%%%%%%%%%%%%%%%%%%%%%%%%%%%%%%%%%%%%%%%%%%%%%%%%%%%%%%
\begin{proof}
     The assumption that $A$ is an Artin--Schelter Cohen--Macaulay ring entails that there exists $d\in \N$ such that $$H_\fm^i(A) = H_{\fm^{\mathrm{op}}}^i(A^{\mathrm{op}}) = 0$$ for all $i\neq d$.        For $0\leq r\leq s$, set      $$C^{(r)} = C/(f_1,\dots,f_r),\qquad\text{ with }\qquad C^{(0)}=C,$$     $$A^{(r)} = A\otimes_C C^{(r)},\qquad\text{ with }\qquad A^{(0)}=A,$$ and let $\fm_r = (A^{(r)})_{\geq 1}$.  Because $A$ is $C$-flat, $A^{(r)}$ is $C/(f_1,\dots,f_r)$-flat. Since the sequence is $C$-regular, for $r<s$ the image of $f_{r+1}$ is regular on $C/(f_1,\dots,f_r)$, and therefore also on $A^{(r)}$. 
     
     We prove by induction on $r$ that $A^{(r)}$ is left Artin--Schelter
    Cohen--Macaulay and that the local cohomology $H_{\fm}^\bullet(A)$ commutes with base change, \textit{i.e.}
    $$
        H^i_{\fm_r}(A^{(r)})
        \cong H_{\fm}^i(A)\otimes_C C^{(r)}
    $$
    for all $i\in \N$. Note that this entails $f_{r+1},\dots,f_s$ remain regular on $H_{\fm_{r}}^d(A^{(r)})$ when $r< s$.\\
    
    The assertion is immediate when $r=0$. Now suppose that the claim holds for some $r$, where
    $0\leq r\leq s-1$. 
    \begin{itemize}
    \item By~\autoref{prop:koszul_and_flatness} (4) and \autoref{rem::colimit},  \begin{align*}
    \varinjlim_n \underline\Ext_{A^{(r)}}^i( A^{(r+1)}/A^{(r+1)}_{\geq n},A^{(r)})&\cong \begin{cases}H_{\fm}^d(A)\otimes_C  C^{(r+1)}
        &\text{ if } i=d+1,\\
        0&\text{otherwise.}
    \end{cases}
    \end{align*}
    
    \item By \autoref{prop::main_spectral_sequence2},
    $$\underline\Ext_{A^{(r)}}^\bullet(A^{(r+1)}/A^{(r+1)}_{\geq n} ,A^{(r)})\ [1]\cong\underline\Ext_{A^{(r+1)}}^\bullet(A^{(r+1)}/A^{(r+1)}_{\geq n},A^{(r+1)}),$$ thus their colimits (taken over $n$) correspond. Combining with the above results in
    $$H_{\fm_{r+1}}^\bullet(A^{(r+1)}) \cong H_{\fm}^\bullet(A)\otimes_C C^{(r+1)}.$$
    \end{itemize}
    Therefore, the local cohomology $H_{\fm_s}^\bullet(A\otimes_C C/\fq)$ is conclusively 
    concentrated in cohomological degree $d$.\\
    
    Finally, the proof for the opposite ring is symmetric when $f_1,\ldots,f_s$ is further regular on $H^d_{\fm^{op}}(A^{\mathrm{op}})$. Hence $A\otimes_C C/\fq$ is Artin--Schelter Cohen--Macaulay.
\end{proof}
%%%%%%%%%%%%%%%%%%%%%%%%%%%%%%%%%%%%%%%%%%%%%%%%%%%%%%%%%%%%%%
%%%%%%%%%%%%%%%%%%%%%%%%%%%%%%%%%%%%%%%%%%%%%%%%%%%%%%%%%%%%%%
For this direction, \textit{going down}, we may define a GK--Cohen--Macaulay variant.
\begin{proposition}[GK-CM: going down]
    \label{prop::GK-CM-flat-family-CM-fibre}
    Let $C$ be a finitely generated commutative
    Gorenstein $\K$-algebra, where $\K$ is a field. Let $A$ be an affine $C$-algebra that is faithfully 
    flat over $C$, and suppose that $C\subseteq Z(A).$ If $A$ is Cohen--Macaulay, then $A\otimes_C(C/\fq)$ is Cohen--Macaulay for every ideal $\fq\subsetneq C$ maximal or generated by a regular sequence.
\end{proposition}
%%%%%%%%%%%%%%%%%%%%%%%%%%%%%%%%%%%%%%%%%%%%%%%%%%%%%%%%%%%%%%
%%%%%%%%%%%%%%%%%%%%%%%%%%%%%%%%%%%%%%%%%%%%%%%%%%%%%%%%%%%%%%
\begin{proof}
    Let $$s = \begin{cases} \operatorname{ht}(\fq)&\text{if $\fq$ is maximal},\\
    \text{the length of the regular sequence generating $\fq$}&\text{otherwise,}
    \end{cases}$$
    so that the definition of $s$ is consistent with  the degree shift in \autoref{prop::main_spectral_sequence2} and write $ A(\fq):=A\otimes_C C/\fq\cong A/\fq A $.  \medskip%Faithful flatness gives $A(\fq)\neq0$. 

    By \autoref{prop::main_spectral_sequence2}, every finitely generated left $A(\fq)$-module $M$ satisfies
    \begin{equation}\label{eq::cm-down1}
        \Ext_A^i(M,A)=0
        \qquad\text{for }i<s,
    \end{equation}
    and
    \begin{equation}\label{eq::cm-down2}
        \Ext_{A(\fq)}^p(M,A(\fq))
        \cong
        \Ext_A^{p+s}(M,A)
        \qquad\text{for every }p\in\N.
    \end{equation}
    By \eqref{eq::cm-down2}, we obtain
    $$
        \Ext_A^s(A(\fq),A)
        \cong
        \Hom_{A(\fq)}(A(\fq),A(\fq))
        \cong A(\fq).
    $$
    Since faithful flatness ensures that $A(\fq)\neq0$, equations \eqref{eq::cm-down1},
    and \eqref{eq::cm-down2} give
    $$
        j_A(A(\fq))=s.
    $$
    Because $A$ is Cohen--Macaulay,
    \begin{equation}\label{eq::cm-down3}
        \GKdim A(\fq)
        =\GKdim A-j_A(A(\fq))
        =\GKdim A-s.
    \end{equation}
    Now let $M$ be a nonzero finitely generated left $A(\fq)$-module. We note that GK-dimension is unchanged under
    restriction of scalars along the map $A\twoheadrightarrow A(\fq)$, \textit{i.e.} $$\GKdim \  _{A(\fq)} M = \GKdim\  _AM,$$ so we just write $\GKdim M$. Equations \eqref{eq::cm-down1} and \eqref{eq::cm-down2} yield
    $$
        j_{A(\fq)}(M)=j_A(M)-s.
    $$
    Using the Cohen--Macaulay property of $A$ and \eqref{eq::cm-down3}, we obtain
    \begin{align*}
        j_{A(\fq)}(M)
            &=j_A(M)-s\\
            &=\GKdim A-\GKdim M-s\\
            &=\GKdim A(\fq)-\GKdim M.
    \end{align*}
    Thus $A(\fq)$ is GK-Cohen--Macaulay. 
\end{proof}
To prove two-sided GK-Cohen--Macaulayness, the same argument applies to $A^{\mathrm{op}}$ for right modules.
%%%%%%%%%%%%%%%%%%%%%%%%%%%%%%%%%%%%%%%%%%%%%%%%%%%%%%%%%%%%%%
%%%%%%%%%%%%%%%%%%%%%%%%%%%%%%%%%%%%%%%%%%%%%%%%%%%%%%%%%%%%%%
\bigskip

\subsection{Going up}\label{sec::going-up}
We now address the converse: given a flat family and a fibre algebra that is AS Cohen--Macaulay, we show that the property extends to a very general set of fibres. 
First, we observe that we can bound the grade number (over $A$) of modules over a specialization ($A\otimes_C C/\fq$). 
%%%%%%%%%%%%%%%%%%%%%%%%%%%%%%%%%%%%%%%%%%%%%%%%%%%%%%%%%%%%%%
%%%%%%%%%%%%%%%%%%%%%%%%%%%%%%%%%%%%%%%%%%%%%%%%%%%%%%%%%%%%%%
\begin{proposition}\label{prop::ExtAn_CQ}
    Let $C$ be a finitely generated commutative Gorenstein $\K$-algebra, and let $A=\bigoplus_{i\in \N}A_i$ be an $\N$-graded %faithfully 
    flat affine Noetherian $C$-algebra $(C = A_0\subseteq  Z(A))$.
    Assume that $\fq\subsetneq C$ is an ideal generated by a $C$-regular sequence of length $s$. If $A(\fq):=A\otimes_C C/\fq$ is Artin–Schelter Cohen–Macaulay, then the following hold.
    
    \begin{enumerate}[resume]
    \item
    There exists some $d\in \N$ such that
    $$\varinjlim_n\underline\Ext_{A}^{\bullet}( (A(\fq) /(A(\fq) )_{\geq n}),A)$$
    is concentrated in cohomological degree $d$ with $$\varinjlim_n\underline\Ext_{A}^{d}( (A(\fq) /(A(\fq) )_{\geq n}),A) \cong \varinjlim_n\underline\Ext_{A(\fq) }^{d-s}( (A(\fq) /(A(\fq) )_{\geq n}),A(\fq) ).$$
    
    \item 
    If $\fq$ is maximal and $A(\fq)$ is 
    satisfies the $\chi$-condition, then for each $i\in \N$ and $j\in \Z$ there exists $n_{i,j}\in \N$,  where $n_{i,j}$ depends on $i$ and $j$, such that for all $n\geq n_{i,j}$ and $k\le i$, the natural transition maps in the directed system induce the isomorphisms:%~\cite[Proposition 3.5 (1)]{artin1994noncommutative}:
    $$(\underline{\Ext}_{A}^{k}  (A(\fq) /(A(\fq) )_{\geq n_{i,j}},A))_{\geq j} \cong(\underline{\Ext}_{A}^{k}  (A(\fq) /(A(\fq) )_{\geq n},A))_{\geq j}.$$
    In particular, there exists some $d\in \N$  such that the stabilized expression, \textit{i.e.} graded truncation  $(\underline{\Ext}_{A}^{k}  (A(\fq) /(A(\fq) )_{\geq n},A))_{\geq j}$ for all $n\ge n_{i,j}$, vanishes when $k\neq d$.
    \item 
    If $C$ is equidimensional, $\fq$ is maximal and $A(\fq)$ is PI, then (2) holds with $$d=\GKdim_{C/\fq}A(\fq) +\GKdim_\K C$$ and $$j_A(C/\fq)= d,$$ 
     where $$\underline\Ext_A^{d}(C/\fq,A)\cong \underline\Ext_{A(\fq) }^{\GKdim_{C/\fq} A(\fq) }(C/\fq,A(\fq) )\neq 0.$$
     \ifGorenstein
     \item 
     If $C$ is equidimensional, $\fq$ is maximal and $A(\fq)$ is further Artin--Schelter Gorenstein, 
     %and connected over the residue field $C/\fq$, 
    then $$\underline\Ext_A^{i}(C/\fq,A)=0$$ 
    for all $i\neq \id_{A(\fq)}A(\fq) +\GKdim_\K C$ .
    \fi
    \end{enumerate}
\end{proposition}
%%%%%%%%%%%%%%%%%%%%%%%%%%%%%%%%%%%%%%%%%%%%%%%%%%%%%%%%%%%%%%
%%%%%%%%%%%%%%%%%%%%%%%%%%%%%%%%%%%%%%%%%%%%%%%%%%%%%%%%%%%%%%
\begin{proof}
    Suppose $A$ is $\N$-graded. Define the graded irrelevant ideal $\fm(\fq) :=  (A(\fq))_{\geq 1}$.
    \begin{enumerate}
    \item If $A(\fq) $ is Artin–Schelter Cohen–Macaulay, then there exists $d' \in \N$ such that $$H^\bullet_{\fm(\fq)}(A(\fq) ) = \varinjlim_n \underline\Ext_{A(\fq) }^\bullet(A(\fq)/A(\fq)_{\geq n},A(\fq) )$$ is concentrated in $d'$. Hence, (1) is immediate from \autoref{prop::main_spectral_sequence2} with $d = d'+s$ by considering the directed system $M_n:=(A(\fq)/A(\fq)_{\geq n})$. %Indeed, for each $n\in \N$ in the directed system $M_n:=((A/A_{\geq n})\otimes_A A(\fq) )$, we have $$ \Ext_A^i(M_n, A \otimes_A A(\fq) ) = \Ext_A^i(M_n, A), $$ so the colimits over this system coincide and
    
    %%(2)%%%%%%%%%%%%%
    \item If $A(\fq) $ further satisfies the $\chi$-condition, then for all $i' \in \N$ and $j\in \Z$
    there exists $n_{i',j}\in \N$, dependent on $i'$ and $j$, such that for all $n\geq n_{i',j}$ and $k'\leq i'$ $$(\underline{\Ext}_{A(\fq)}^{k'}  (A(\fq) /(A(\fq) )_{\geq n_{i',j}},A(\fq)))_{\geq j}\cong (\underline{\Ext}_{A(\fq)}^{k'}  (A(\fq) /(A(\fq) )_{\geq n},A(\fq)))_{\geq j}  %\text{\cite[proposition 3.5(1)]{artin1994noncommutative} }.
    $$ 
    \cite[Proposition 3.5(1)]{artin1994noncommutative}. By the Artin–Schelter Cohen–Macaulay assumption there exists $d'\in \N$ such that the above stabilization vanishes when $k'\neq d'$. Thus a change-of-rings seen on the graded components,~\autoref{prop::main_spectral_sequence2}, completes (2) with $d=d'+s$.
    
    \item Assume  $A(\fq)$ is PI and connected ($\fq$ maximal).
    Note that $A(\fq)$ is also Noetherian, thus $A(\fq)$ automatically satisfies the $\chi$-condition~\cite[Proposition 5.1]{artin1994noncommutative} so (2) holds for some $d$. %requires N-graded +Noetherian beginning for page 241
    From there,  everything hinges on 
    \begin{align*}
    \GKdim_{C/\fq} A(\fq) =\depth A(\fq)  &= \min\{i\mid\underline\Ext_{A(\fq) }^i(C/\fq,A(\fq) )\neq 0\}\\
    &= \inf R \Gamma_{(A(\fq) )_{\geq 1}}(A(\fq) )\qquad\text{by~\autoref{rem::inequality_depth_fbn_cm}}\\
    &= \sup R \Gamma_{(A(\fq) )_{\geq 1}}(A(\fq) )\\
    &= d'=d-s.
    \end{align*}
     Because $C$ is Gorenstein and equidimensional
     and $\fq$ is maximal, $s = \GKdim_\K C$. Therefore (3) also follows from~\autoref{prop::main_spectral_sequence2}.
    %%(3)%%%%%%%%%%%
    \ifGorenstein
    \item The last result is also direct from ~\autoref{prop::main_spectral_sequence2} with the definition of Artin--Schelter Gorenstein: $ \underline\Ext_A^{p+s} (C/\fq,A) \cong \underline\Ext_{A(\fq)}^p (C/\fq,A(\fq))$, where $s= \GKdim_\K C$, and AS Gorenstein vanishing on the right leaves only $ p=\id_{A(\fq)}A(\fq). $\qedhere
    %%(3)%%%%%%%%%%%
    \fi
    \end{enumerate}
\end{proof}
%%%%%%%%%%%%%%%%%%%%%%%%%%%%%%%%%%%%%%%%%%%%%%%%%%%%%%%%%%%%%%
%%%%%%%%%%%%%%%%%%%%%%%%%%%%%%%%%%%%%%%%%%%%%%%%%%%%%%%%%%%%%%
The same arguments applied to the opposite rings prove the corresponding assertions for $A^{\mathrm{op}}$.
%%%%%%%%%%%%%%%%%%%%%%%%%%%%%%%%%%%%%%%%%%%%%%%%%%%%%%%%%%%%%%
\begin{remark}
    \autoref{prop::ExtAn_CQ} also holds when $\fq$ is maximal in $C$,
    without any restriction on its generating set, after replacing
    $s$ by $\operatorname{ht}(\fq)$.
\end{remark}
%%%%%%%%%%%%%%%%%%%%%%%%%%%%%%%%%%%%%%%%%%%%%%%%%%%%%%%%%%%%%%
This observation is particularly useful, as it allows one to ``sandwich’’ the cohomology of a finitely generated $A$-module inside a prescribed range, leading to the following criterion when a fibre is Artin–Schelter Cohen–Macaulay.
%%%%%%%%%%%%%%%%%%%%%%%%%%%%%%%%%%%%%%%%%%%%%%%%%%%%%%%%%%%%%%
\begin{proposition}\label{prop::isom_over_C_ideal}
    Let $C$ be a finitely generated commutative Gorenstein
    $\K$-domain, and let $A=\bigoplus_{i\in\N}A_i$
    be a Noetherian $\N$-graded, affine, and %faithfully 
    flat $C$-algebra $(C =  A_0\subseteq Z(A))$.
    
    Let $f_1,\ldots,f_s$, $s\geq 1 $, form a regular sequence in $C$ that generates a proper ideal $\fq\subseteq C$, and set
    $$
    C^{(0)}:=C,\qquad
    C^{(r)}:= C/(f_1,\dots,f_r),\qquad C^{(s)} = C/\fq,
    $$
    $$
    A^{(0)}:=A,\qquad
    A^{(r)}:=A\otimes_C C^{(r)},\qquad A^{(s)} = A(\fq)
    $$
    for $1\leq r\leq s$.
    If $A^{(s)}$ is Artin–Schelter Cohen–Macaulay, then the following hold.
    \begin{enumerate}[leftmargin=*]
    \item
    There exists $d\in\N$ such that for every
    $i\neq d$,
    $$
    \varinjlim_n
    \underline\Ext_{A^{(s-1)}}^i(A^{(s-1)}/(A^{(s-1)})_{\geq n},A^{(s-1)})
    =(f_s)(\varinjlim_n\underline\Ext_{A^{(s-1)}}^i(A^{(s-1)}/(A^{(s-1)})_{\geq n},A^{(s-1)})).
    $$
    \item If $\fq\subseteq C$ is maximal and
    $A(\fq)$
    satisfies the $\chi$-condition, then there exists $d\in\N$ such that for all $j\in \Z$ and $i\in \N\setminus\{d\}$, there exists $n_{i,j}\in \N$ such that
    $$(\underline\Ext_{A^{(s-1)}}^i(A^{(s-1)}/(A^{(s-1)})_{\geq n},A^{(s-1)}))_{\geq j}
    = (f_s)(\underline\Ext_{A^{(s-1)}}^i(A^{(s-1)}/(A^{(s-1)})_{\geq n},A^{(s-1)}))_{\geq j}
    $$
    for all $n\geq n_{i,j}$.
    
    \item If $\fq\subseteq C$ is maximal and
    $A(\fq)$ is PI,
    then  $$\underline\Ext_{A^{(s-1)}}^i(A^{(s-1)}/(A^{(s-1)})_{\geq1},A^{(s-1)})
    = (f_s)(\underline\Ext_{A^{(s-1)}}^i(A^{(s-1)}/(A^{(s-1)})_{\geq1},A^{(s-1)}))
    $$
    for every $i<\GKdim_{C/\fq}A(\fq)$.
    
    \ifGorenstein
    \item If $\fq\subseteq C$ is maximal and
    $A(\fq)$ is also Artin–Schelter Gorenstein and connected over the residue field $C/\fq$
    , then  $$\underline\Ext_{A^{(s-1)}}^i(A^{(s-1)}/(A^{(s-1)})_{\geq1},A^{(s-1)})
    = (f_s)(\underline\Ext_{A^{(s-1)}}^i(A^{(s-1)}/(A^{(s-1)})_{\geq1},A^{(s-1)}))
    $$
    for every $i\neq \id_{A(\fq)}A(\fq).$
    \fi
    \end{enumerate}
\end{proposition}
%%%%%%%%%%%%%%%%%%%%%%%%%%%%%%%%%%%%%%%%%%%%%%%%%%%%%%%%%%%%%%
%%%%%%%%%%%%%%%%%%%%%%%%%%%%%%%%%%%%%%%%%%%%%%%%%%%%%%%%%%%%%%
\begin{proof}
    For any $A^{(s-1)}$-module $M$, the inclusion  $$\underline\Ext_{A^{(s-1)}}^i(M,A^{(s-1)})\supseteq (f_s) \underline\Ext_{A^{(s-1)}}^i(M,A^{(s-1)})$$ is always true. Hence, it remains to prove the converse.
    
    Let $\overline f_s$ denote the image of $f_s$ in $C^{(s-1)}$. Applying \autoref{prop::ExtAn_CQ} to the $C^{(s-1)}$-algebra $A^{(s-1)}$ and the ideal $(\overline f_s)$,
    %NOTE: showing the inherited hypotheses is routine
    there exists some $d'\in \N$
    such that $$\varinjlim_n\underline\Ext_{A^{(s-1)}}^i(A^{(s)}/(A^{(s)})_{\geq n},A^{(s-1)})=0$$ whenever $i\neq d'$.
    Thereby, \autoref{prop:koszul_and_flatness}~(1) and \autoref{rem::colimit} \footnote{The module $A^{(s-1)}/(A^{(s-1)})_{\ge n} $ is flat over $C^{(s-1)} $ and the image of $f_s$ is $C^{(s-1)}$-regular.},
    prove (1) with $d = d'-1$ when applied degreewise.
    
    \ifGorenstein
    Similarly, (2), (3) and (4)
    \else
    Similarly, (2) and (3)
    \fi
    are immediate from~ \autoref{prop::ExtAn_CQ} and~\autoref{prop:koszul_and_flatness}~(1).
\end{proof}
%%%%%%%%%%%%%%%%%%%%%%%%%%%%%%%%%%%%%%%%%%%%%%%%%%%%%%%%%%%%%%
%%%%%%%%%%%%%%%%%%%%%%%%%%%%%%%%%%%%%%%%%%%%%%%%%%%%%%%%%%%%%%
\ifproofs
{\color{blue}
\begin{remark}\label{rem::C_graded}
    Suppose $A$ and $M\in Mod_{f.g.}(A)$ are both $\N$-graded. If one were to lift the assumption that $C= A_0$, but $C$ was to remain central, and $f_j$ is homogeneous of strictly positive degree, then $\underline\Ext_A^i(M,A) = (f_j)\underline\Ext_A^i(M,A)$ would imply $\underline\Ext_A^i(M,A)=0$ since $\underline\Ext_A^i(M,A)$ is left bounded ( internal-degree-wise)~\cite[Proposition 1.3©]{artin1994noncommutative}.
\end{remark}}
\fi
%%%%%%%%%%%%%%%%%%%%%%%%%%%%%%%%%%%%%%%%%%%%%%%%%%%%%%%%%%%%%%
This previous result screams Nakayama’s lemma, and in fact,
we show that under reasonable assumptions on $A$ and $C$, most of the $\Ext$ groups that  contribute to the local cohomology  $H^\bullet_{\fm }(A)$, where $\fm=A_{\geq1 }$, the depth calculation are torsion.
%%%%%%%%%%%%%%%%%%%%%%%%%%%%%%%%%%%%%%%%%%%%%%%%%%%%%%%%%%%%%%
%%%%%%%%%%%%%%%%%%%%%%%%%%%%%%%%%%%%%%%%%%%%%%%%%%%%%%%%%%%%%%
\begin{corollary}\label{cor::torsion}
Let $C$ be a finitely generated commutative Gorenstein $\K$-domain, and let $A=\bigoplus_{i\in \N}A_i$ be a Noetherian, $\N$-graded, affine, and %faithfully 
flat $C$-algebra $(C =  A_0\subseteq Z(A))$.
If $\fq = (f_1,\dots,f_s)$, for $s\geq 1$, is an
ideal generated by a regular sequence in $C$ such that $A(\fq):=A\otimes_C C/\fq$ is Artin–Schelter Cohen–Macaulay, then the following hold:
\begin{enumerate}\item If  $\fq\subseteq C$ is maximal and
$A(\fq)$ satisfies the $\chi$-condition, then there exists $d\in \N$ subject to the constraint that for all $j\in \Z$ and $i\in \N\setminus\{d\}$, there exists $n_{i,j}\in \N$ such that
$$(\underline\Ext^i_A(A/A_{\geq n}, A))_j$$ is finitely generated and torsion over $C$ for all $n\geq n_{i,j}$.

\item  If the $\widehat{\chi}$-condition holds in $A$, then there exists $d\in \N$ such that for all $i\neq d$ and for all $j\in \Z$, the graded pieces
$$(\varinjlim_n\underline\Ext^i_A(A/A_{\geq n}, A))_j$$ are torsion over $C$.
%%%%%
\item If $A$ is PI, $C$ is equidimensional and finitely generated as a domain over $\K$ and $\fq$ maximal, then for all $i<\GKdim_{C/\fq} A(\fq)$    the module $\underline\Ext^i_A(A/A_{\ge 1}, A)$ is  torsion over $C$.
\ifGorenstein
\item If $C$ is equidimensional,  $\fq$ maximal and $A(\fq)$ is Artin–Schelter Gorenstein, then for all $i\neq \id_{A(\fq)}A(\fq)$
the module $\underline\Ext^i_A(A/A_{\ge 1}, A)$ is  torsion over $C$.
\fi
\end{enumerate}

\end{corollary}
%%%%%%%%%%%%%%%%%%%%%%%%%%%%%%%%%%%%%%%%%%%%%%%%%%%%%%%%%%%%%%
%%%%%%%%%%%%%%%%%%%%%%%%%%%%%%%%%%%%%%%%%%%%%%%%%%%%%%%%%%%%%%
\begin{proof}
    For $0\leq r\leq s$, define
    $$
    C^{(0)}:=C,\qquad
    C^{(r)}:=C/(f_1,\dots,f_r),\qquad
    C^{(s)}=C/\fq,
    $$
    $$
    A^{(0)}:=A,\qquad
    A^{(r)}:=A\otimes_C C^{(r)},\qquad
    A^{(s)}=A(\fq),
    $$
    and $M_{n,r}:=(A/A_{\geq n})\otimes_C C^{(r)}\cong(A^{(r)}/(A^{(r)})_{\geq n}).$
    \begin{enumerate}[leftmargin=*]
    \item Suppose $\fq$ is maximal satisfies the $\chi$-condition. Then $A(\fq)$ is connected over $C/\fq$  ($A_0=C$). For convenience, set
    $$ E_{r,n}^i := \underline\Ext_{A^{(r)}}^i(M_{n,r},A^{(r)}), \qquad 0\leq r\leq s.$$
    By \autoref{prop::isom_over_C_ideal}, there exist $d\in\N$ and $n_{i,j}\in\N$ such that
    $$ (E_{s-1,n}^i)_j = (f_s)(E_{s-1,n}^i)_j $$
    whenever $i \neq d$, $j\in\Z$, and $n\geq n_{i,j}$.
    
    We claim that $(E_{r,n}^i)_j$ is $C$-torsion for $ 0\le r< s$ whenever $i \neq d$, $j\in \Z$ and $n\geq n_{i,j}$. In particular, we show there exists $a_{r,i,j,n}\in C$ such that $$ (a_{r,i,j,n})+\fq=C \qquad\text{and}\qquad a_{r,i,j,n}(E_{r,n}^i)_j=0. $$ Since $A$ is Noetherian, the modules $E_{r,n}^i$ that occur hereinafter are finitely generated $A^{(r)}$-modules ~\cite[Proposition 3.1 (4)]{artin1994noncommutative}, and hence $(E_{r,n}^i)_j$ are finite $C^{(r)}$-modules and thus finite $C$-modules via the quotient map $C\twoheadrightarrow C^{(r)}$. Start with $r=s-1$, pick $i \neq d$, and fix $j\in\Z$ and $n\geq n_{i,j}$. If $(E_{s-1,n}^i)_j=0$, set $a_{s-1,i,j,n}=1$. Otherwise, suppose $(E_{s-1,n}^i)_j$ is nonzero. Since $$ (E_{s-1,n}^i)_j = (f_s)(E_{s-1,n}^i)_j, $$ the generalized Nakayama lemma asserts the existence of an element $ a_{s-1,i,j,n}\in C$ such that $$a_{s-1,i,j,n} \equiv1\pmod{\fq}\qquad\text{and}\qquad a_{s-1,i,j,n}(E_{s-1,n}^i)_j=0.$$
    We now proceed by descending induction on $r$, from $s-1$ to $1$.
    Assume there exists $a_{r,i,j,n}\in C$ such that
    $$
    (a_{r,i,j,n})+\fq=C \qquad\text{and}\qquad a_{r,i,j,n}(E_{r,n}^i)_j=0
    $$
    for $1\leq r\leq s-1$ and $i\neq d$.
    
    If $(E_{r-1,n}^i)_j=0$, set $a_{r-1,i,j,n}=1$. Otherwise, suppose
    $(E_{r-1,n}^i)_j$ is nonzero and consider the short exact sequence
    of $A^{(r-1)}$-modules
    \begin{equation}\label{eq::torsion-ses}
        0\longrightarrow M_{n,r-1}
        \xrightarrow{\cdot f_r}
        M_{n,r-1}
        \longrightarrow M_{n,r}
        \longrightarrow0,
    \end{equation}
    which gives rise to the long exact sequence 
    $$ \dots\to E_{r-1,n}^i \xrightarrow{\cdot f_r} E_{r-1,n}^i \longrightarrow \underline\Ext_{A^{(r-1)}}^{i+1}     (M_{n,r},A^{(r-1)})\to\dots\ \ . $$
    Using change of rings from \autoref{prop::main_spectral_sequence2}, this becomes $$ \dots\to E_{r-1,n}^{i} \xrightarrow{\cdot f_r} E_{r-1,n}^{i} \longrightarrow E_{r,n}^{i}\to \dots . $$ After extracting the $j$-th graded component, we obtain an injection 
    $$ \frac{(E_{r-1,n}^i)_j}      {f_r(E_{r-1,n}^i)_j} \hookrightarrow (E_{r,n}^i)_j. $$
    Consequently, $ a_{r,i,j,n}(E_{r-1,n}^i)_j \subseteq f_r(E_{r-1,n}^i)_j $.  Since $(E_{r-1,n}^i)_j$ is a finite $C$-module, the generalized Cayley--Hamilton theorem gives a monic polynomial $$ p(t)=t^m+c_1t^{m-1}+\cdots+c_m, \qquad c_\ell\in(f_r)^\ell, $$ such that multiplication by $p(a_{r,i,j,n})$ is zero on $(E_{r-1,n}^i)_j$. Set 
    $$ a_{r-1,i,j,n}:=p(a_{r,i,j,n}). $$ 
    Since $f_r\in\fq$, we have $$ a_{r-1,i,j,n} \equiv a_{r,i,j,n}^m\pmod{\fq}. $$ Since $(a_{r,i,j,n})+\fq=C$, it follows that $$ (a_{r-1,i,j,n})+\fq=C. $$ In particular, $a_{r-1,i,j,n} \neq 0$, and hence $(E_{r-1,n}^i)_j$ is either zero or $C$-torsion. This completes the induction. Thus (1) follows with $d$ chosen from \autoref{prop::isom_over_C_ideal}.
    %(2)%%%%%%%%%%%%%%%%
    \item Suppose that $A$ satisfies the $\widehat{\chi}$-condition. Then $A^{(r)}$ satisfies the $\widehat{\chi}$-condition for all $0\leq r\leq s$ by~\autoref{prop::descend_hat_chi}. Therefore the graded components of $$
    E_{r}^i:=
    \varinjlim_n\underline\Ext_{A^{(r)}}^i(M_{n,r},A^{(r)})
    $$
    are finite $C^{(r)}$ and $C$-modules. Since filtered colimits preserve the relevant exact sequences, the induction used in (1) shows that $(E_r^i)_j$ is torsion for every $i \neq d$ and $j\in\Z$, where $d$ is given by \autoref{prop::isom_over_C_ideal}.
    %(3)%%%%%%%%%%%%%%%%
    \item  
    Now assume $A$ is PI and $\fq$ is maximal. Here
    $A\otimes_C C/\fq$ is connected over the residue field $C/\fq$ and PI. Because $C$ is an  equidimensional finite-type domain and 
    $\fq$ is maximal and generated by a regular sequence of length $s$, $ s=\GKdim_\K C$. Part (3) is proved in a similar fashion to part (1). By \autoref{prop::isom_over_C_ideal}, it follows that
    \begin{equation*}
        \underline\Ext_{A^{(s-1)}}^i(M_{1,s-1},A^{(s-1)})
        = (f_s)(\underline\Ext_{A^{(s-1)}}^i(M_{1,s-1},A^{(s-1)}))
    \end{equation*}
    for the finitely many $ i<\GKdim_{C/\fq}A(\fq)$. %$0\leq i<\GKdim A-1$.
    Fix $i$ in the prescribed range and set
    $$E_{r}^i:=\underline\Ext_{A^{(r)}}^i(M_{1,r},A^{(r)}),
    \qquad 0\leq r\leq s.$$
    Since $A^{(r)}$ is Noetherian and $M_{1,r}$ is a finitely generated
    graded $A^{(r)}$-module, $E_r^i$ is a finitely generated graded
    $A^{(r)}$-module~\cite[Proposition 3.1 (4)]{artin1994noncommutative}.
    We claim that $E_{s-1}^i$ is $C$-torsion.
    
    Choose a finite interval $\mathcal J\subseteq \Z$ large enough so the graded components $\{(E_{s-1}^i)_{j}\}_{j\in \mathcal J}$ contain a generating set of $E_{s-1}^i$. Since $E_{s-1}^i = (f_{s})E_{s-1}^i$ and $f_s\in C= A_0$, we obtain an induced correspondence on the graded pieces $(E_{s-1}^i)_j= (f_{s})(E_{s-1}^i)_j$ for all ${j\in \mathcal J}$, thus $$\bigoplus_{j\in \mathcal J} (E_{s-1}^i)_j  = (f_s)\bigoplus_{j\in \mathcal J} (E_{s-1}^i)_j .$$ 
    Since $ \bigoplus_{j\in\mathcal J}(E_{s-1}^i)_j $ is finitely generated over $C^{(s-1)}$, it is also finitely generated over $C$ via the quotient map $C\twoheadrightarrow C^{(s-1)}$. By generalized Nakayama lemma there exists $(a_{s-1,i}\in C)$ such that 
    $$
    (a_{s-1,i})+\fq=C
    \qquad\text{and}\qquad
    a_{s-1,i}\bigoplus_{j\in\mathcal J}(E_{s-1}^i)_j=0.
    $$
    Because those graded components contain a generating set of $E_{s-1}^i$, it follows that ${a}_{s-1,i}E_{s-1}^i = 0$. This completes the proof of the claim. 
    
    A similar induction as in (1), with $n=1$, propagates torsion from $E_{s-1}^i$ down to $E_0^i$, using the injections $$ E_{r-1}^i/f_rE_{r-1}^i\hookrightarrow E_r^i. $$ At each step, Cayley--Hamilton is applied to a finite direct sum of graded components containing a generating set, rather than to a single graded component. Hence $$ E_0^i=\underline\Ext_A^i(A/A_{\ge1},A) $$ is $C$-torsion for every $i<\GKdim_{C/\fq}A(\fq)$. 
    %(3)%%%%%%%%%%%%%%%%
    \ifGorenstein
     \item  The proof of the torsion statement in (4) is no different than the proof in (3) but in a different range for the cohomological degree $i$.\fi\qedhere
    \end{enumerate}
\end{proof}
%%%%%%%%%%%%%%%%%%%%%%%%%%%%%%%%%%%%%%%%%%%%%%%%%%%%%%%%%%%%%%
%%%%%%%%%%%%%%%%%%%%%%%%%%%%%%%%%%%%%%%%%%%%%%%%%%%%%%%%%%%%%%
These results behave well under localization of $C$, in particular when $\Spec C$ is smooth.
%%%%%%%%%%%%%%%%%%%%%%%%%%%%%%%%%%%%%%%%%%%%%%%%%%%%%%%%%%%%%%
%%%%%%%%%%%%%%%%%%%%%%%%%%%%%%%%%%%%%%%%%%%%%%%%%%%%%%%%%%%%%%
\begin{remark}[Compatibility with central localization]
\label{rem::central-localization}
    Keeping the setting of \autoref{cor::torsion},
    given that $C\subseteq Z(A)$, localization at any multiplicatively closed subset of $C$ satisfies the Ore condition, so $A_\fp := A \otimes_C C_\fp$ is well-defined for all $\fp\in \Spec C$. This localization preserves grading, flatness, Noetherianity, and affineness of $A_\fp$ over $C_\fp$,  and the Gorensteinness of $C_\fp$. Since $A$ is Noetherian and $A/A_{\geq n}$ is finitely generated, localization also commutes with the $\underline\Ext$ functors, \textit{i.e.}
    $$\underline\Ext_A^i(A/A_{\geq n},A)_\fp\cong\underline\Ext_{A_\fp}^i(A_\fp/(A_\fp)_{\geq n},A_\fp).$$
    Furthermore, since for each $n \in \mathbb{N}$, there exists a natural graded isomorphism $$(A/A_{\geq n})_\fp \cong A_\fp/(A_\fp)_{\geq n}$$
    and since localization is exact and commutes with filtered colimits, it also commutes with local cohomology. Specifically, $$ (H_\fm^i(A))_\fp \cong H_{\fm_\fp}^i(A_\fp), $$
    for $\fm_\fp=(A_\fp)_{\geq1}.$\medskip
    
    Since $C$ is a domain, for any $C$-module $M$,
    if $M_\fq$ is a torsion $C_\fq$-module, then $M$ is also torsion over
    $C$. 
     
    Suppose $\Spec C$ is smooth and irreducible of dimension $s$.  
    Then the local ring $C_{\fq}$ is a regular local ring of dimension $s$ \cite[Tag 056S]{stacks-project}. Hence, $\fq C_\fq$ is generated by a regular sequence $(\frac{f_1}{1}, \dots, \frac{f_s}{1})$ in $C_\fq$, where $f_i\in \fq$~\cite[Tag 00NN]{stacks-project}. Define the $C$ module
    $$M = \fq/(f_1,\ldots,f_s)$$
    and $$ M_i= ((f_1,\ldots,f_{i-1}):f_i)/(f_1,\ldots,f_{i-1}).$$
    Under localization, the modules $M_\fq=0$ and $(M_i)_\fq=0$. 
    Since $M$ and the $M_i$'s are finitely generated, there exists $g_0, g_1,\dots,g_s \notin\fq$ such that 
    $$M_{g_0}=0 \qquad \text{and}\qquad (M_i)_{g_i} = 0.$$
    Define $g = \prod_{k=0}^dg_k$. Then 
    % spreading-out-from-a-stalk argument
    \begin{itemize}
        \item $M_g = 0$, meaning $\fq C_{g}=(f_1,\ldots,f_s)C_{g}$ and
        \item $(M_i)_g=0$ for all $i$, meaning the sequence $f_1,\ldots,f_s$ is regular in $C_g$.
    \end{itemize}
    Now, if $C$ is finitely generated
    algebra over $\K$, so is $C_g$. 
    When considering $A_g$, $C_g$, and the ideal $(f_1,\dots, f_s)$, if \autoref{cor::torsion} establishes the presence of $C_g$-torsion in a particular localized $\Ext$-group, their graded components, or the graded components of their colimit, then this torsion extends to $C$-torsion in the corresponding non-localized modules. 
\end{remark}
%%%%%%%%%%%%%%%%%%%%%%%%%%%%%%%%%%%%%%%%%%%%%%%%%%%%%%%%%%%%%%
%%%%%%%%%%%%%%%%%%%%%%%%%%%%%%%%%%%%%%%%%%%%%%%%%%%%%%%%%%%%%%
This suffices to prove that an Artin–Schelter Cohen–Macaulay fibre allows one to \textit{go up} to obtain AS Cohen--Macaulay generically on the fibres of $A$: a flat family of noncommutative algebras parametrized by smooth and irreducible affine schemes.
%%%%%%%%%%%%%%%%%%%%%%%%%%%%%%%%%%%%%%%%%%%%%%%%%%%%%%%%%%%%%%
%%%%%%%%%%%%%%%%%%%%%%%%%%%%%%%%%%%%%%%%%%%%%%%%%%%%%%%%%%%%%%
\begin{lemma}[Genericity of AS Cohen--Macaulay]
\label{lem::genAS-CM}
    Let $\K$ be an algebraically closed field and let $C$ be a  finitely
    generated regular $\K$-integral domain with $\dim C\geq 1$.
    Let $A=\bigoplus_{i\in\N}A_i$ be an affine, Noetherian, 
    %faithfully 
    flat $\N$-graded $C$-algebra with $C= A_0\subseteq Z(A).$ Suppose there exists a maximal ideal $\fq\subseteq C$ such that the specialization
    $$
    A(\fq):=A\otimes_C C/\fq
    $$
    is Artin–Schelter Cohen–Macaulay.
    
    \begin{enumerate}
        \item Suppose that $\K$ is uncountable. If either
        \begin{enumerate}
        \item $A(\fq)$ and $(A(\fq))^{\mathrm{op}}$
        satisfy the $\chi$-condition,  or
        \item $A$ and $A^{\mathrm{op}}$ satisfy the $\widehat\chi$-condition,
        \end{enumerate}
        then the fibre $A(\fp)=A\otimes_C C/\fp$ is left Artin–Schelter Cohen–Macaulay for every closed point $\fp$ in the complement of a countable union of proper Zariski-closed
        subsets of $\Spec C$.
        
        \item If $A$ is PI, then there exists a nonempty
        Zariski-open subset $U\subseteq\Spec C$ such that $A(\fp)=A\otimes_C C/\fp$ is
        Artin–Schelter Cohen–Macaulay for every closed point $\fp\in U$.
    \end{enumerate}
\end{lemma}
%%%%%%%%%%%%%%%%%%%%%%%%%%%%%%%%%%%%%%%%%%%%%%%%%%%%%%%%%%%%%%
%%%%%%%%%%%%%%%%%%%%%%%%%%%%%%%%%%%%%%%%%%%%%%%%%%%%%%%%%%%%%%
\begin{proof}
    Write $$\fm := A_{\geq 1},\qquad \fm^{\mathrm{op}} := A^{\mathrm{op}}_{\geq 1},\qquad A(\fp):=A\otimes_C C/\fp\qquad \text{and}\quad A^{\mathrm{op}}(\fp):=A^{\mathrm{op}}\otimes_C C/\fp$$ for $\fp\in \MaxSpec C$. 
    Set $s = \dim C.$\medskip
    \begin{enumerate}
    \item[(1.a)] Suppose $A(\fq)$ satisfies the $\chi$-condition.
    Then \autoref{cor::torsion}(1) together with \autoref{rem::central-localization} supplies $d$ and $n_{i,j}$ such that $ (\underline\Ext_A^i(A/A_{\geq n},A))_j$ is  $C$-torsion for $i\neq d$ and $n\geq n_{i,j}$. %Because $C$ is a domain, if the relevant modules are torsion after localization, then they are globally $C$-torsion.
    Set
    $$ \mathcal S:= \{     (i,j,n)\ |\     i \neq d, j\in \Z, n\geq n_{i,j},\      (\underline\Ext_A^i(A/A_{\geq n},A))_j\neq0 \} \subseteq\N\times\Z\times\N.$$
    If $\mathcal S$ is empty, define $\mathcal B_1=\varnothing$. If $\mathcal S$ is not empty, then, for all $(i,j,n)\in\mathcal S$,
    $$ I_{i,j,n}=\Ann_C((\underline\Ext_A^i(A/A_{\geq n},A))_j)$$ is a nonzero ideal.
    Define $$ \mathcal B_1 := \bigcup_{(i,j,n)\in\mathcal S} V( I_{i,j,n}). $$
    
    Since $(\underline\Ext_A^d(A/A_{\ge n},A))_j$ is a finite $C$-module for every $n$ and $j$, Grothendieck’s generic freeness lemma~\cite[Theorem 14.4]{eisenbud2013commutative} yields a nonzero
    $h_{n,j} \in C$ such that $$(\underline\Ext_A^d(A/A_{\ge n},A))_j[h_{n,j}^{-1}]$$ is a free $C[h_{n,j}^{-1}]$-module. Let
    $$
    \mathcal B_2 := \bigcup_{\substack{j\in\mathbb Z\\ n\in\mathbb N}} ( V(h_{n,j})).
    $$ 
    Symmetrically, one can repeat the process to find $\mathcal B_1^{\mathrm{op}}$ and  $\mathcal B_2^{\mathrm{op}}$ for $A^{\mathrm{op}}$ and the corresponding modules.
    
    We claim that, when $\fp\in\Spec C\setminus(\mathcal B_1\cup\mathcal B_2\cup \mathcal B_1^{\mathrm{op}}\cup\mathcal B_2^{\mathrm{op}})$ is a closed point, 
    $A(\fp)$ is Artin--Schelter Cohen--Macaulay.

    Set $\fm_\fp = (A_\fp)_{\geq 1}$. 
    When $\fp$ avoids $\mathcal B_1$, this is equivalent to $\fp$ being comaximal with each of the annihilators    
    $\Ann_C((\underline\Ext_A^i(A/A_{\geq n},A))_j)$   
    for all $(i,j,n)\in \mathcal S$. As a consequence, for $i\neq d$ and $j\in \Z$ and $n\geq n_{i,j}$, \begin{equation}\label{eq::torsion-arising-equality}((\underline\Ext_A^i(A/A_{\geq n},A))_j)_\fp \cong (\underline\Ext_{A_\fp}^i(A_\fp/(A_\fp)_{\geq n},A_\fp))_j=0.
    \end{equation}
    Since the tail is cofinal, taking the colimit yields $$
    (\varinjlim_n (\underline\Ext_{A_\fp}^i(A_\fp/(A_\fp)_{\geq n},A_\fp)))_j \cong (H_{\fm_\fp}^i(A_\fp))_j=0
    $$
    for all $i\neq d$, $j\in \Z$ and $n\ge n_{i,j}$
    and thus
    $$H_{\fm_\fp}^i(A_\fp)=0 \qquad \forall i\neq d.$$
    In other words, $A_\fp$ is left Artin--Schelter Cohen--Macaulay. By avoiding $\mathcal B_1^{\mathrm{op}}$, we reach $$H_{\fm_\fp^{\mathrm{op}}}^i(A_\fp^{\mathrm{op}})=0 \qquad \forall i\neq d.$$ Since $\Spec C$ is smooth and irreducible of dimension $s$,
    $C_\fp$ is a local ring where the maximal ideal is generated by a regular sequence of length $s$. Let $g_1,\dots, g_s$ be such a generating set for the maximal ideal of $C_\fp$. Since 
    $\fp\notin \mathcal B_2$, $$((\underline\Ext_A^d(A/A_{\ge n},A))_j)_\fp \cong (\underline\Ext_{A_\fp}^d(A_\fp/(A_\fp)_{\ge n},A_\fp))_j$$ is free as $C_\fp$-module for all $n\in \N$ and $j\in \Z$. Hence $\underline\Ext_{A_\fp}^d(A_\fp/(A_\fp)_{\ge n},A_\fp)$ is a free $C_\fp$-module for every $n\in \N$.
    Consequently, by flatness of filtered colimit over $C_\fp$, $\{g_1,\dots, g_s\}$ is a regular sequence on $\underline\Ext_{A_\fp}^d(A_\fp/(A_\fp)_{\ge n},A_\fp)$ for all $n$ and $H_{\fm_\fp}^d(A_\fp)$. Idem goes when avoiding $\mathcal B_2^{\mathrm{op}}$; \textit{i.e.}  $\{g_1,\dots, g_s\}$ is a regular sequence on $H_{\fm_\fp^{\mathrm{op}}}^d(A_\fp^{\mathrm{op}})$.
    By \autoref{prop::CM-flat-family-CM-fibre}, $A(\fp)\cong A_\fp/(g_1,\dots,g_s)$ is left Artin--Schelter Cohen--Macaulay.
    
    \item[(1.b)] Suppose the two-sided $\widehat\chi$-condition holds. By \autoref{cor::torsion}~(2) and \autoref{rem::central-localization}, there exists $d\in\N$ such that $(H_\fm^i(A))_j$ is $C$-torsion for every $i\neq d$ and $j\in\Z$. Moreover, the relative $\widehat{\chi}$-condition and $A_0=C$ imply that every $(H_\fm^d(A))_j$ is a finite $C$-module for every $j\in \Z$. Define    
    $$ \mathcal B_1:= \bigcup_{\substack{i \neq d\\j\in\Z}} V(\Ann_C((H_\fm^i(A))_j)) $$ 
    and 
    $$ \mathcal B_2 := \bigcup_{j\in\Z}    V(h_j), $$ 
    where $h_j\in C$ is nonzero and such that $(H_\fm^d(A))_j[h_j^{-1}]$ is free as a $C[h_j^{-1}]$-module~\cite[Theorem 14.4]{eisenbud2013commutative}. Again, both sets are countable unions of proper Zariski-closed sets. If $ \fp \notin\mathcal B_1\cup\mathcal B_2, $ then $ (H_\fm^i(A))_\fp =0 $ for $(i\neq d), $ and there exists a regular sequence in $C_\fp$ that generates $\fp C_\fp$ and that acts regularly on $(H_\fm^d(A))_\fp $. Therefore, echoing the localization, regular-element, and change of rings arguments from (1.a) shows that $A(\fp)$ is Artin--Schelter Cohen--Macaulay from one side.
    
    To prove two-sided AS Cohen--Macaulayness, one can repeat the argument for $A^{\mathrm{op}}$ when $A^{\mathrm{op}}$ satisfies the $\widehat\chi$-condition to find a corresponding countable union of set of exceptional Zariski-closed sets. Then the two-sided version of (1) is proved by combining the exceptional loci of $A$ and $A^{\mathrm{op}}$.
    
    \item[(2)] Now assume that $A$ is PI. In this setting, whether a fibre algebra is AS Cohen--Macaulay is contingent on its depth. Define
    $$E^i:=\underline\Ext_{A}^i(A/A_{\geq1},A)\qquad E_\fp^i:=\underline\Ext_{A_\fp}^i(A_\fp/(A_\fp)_{\geq1},A_\fp) 
    $$
    for $\fp\in \MaxSpec C.$ Let $$g :=\GKdim_{C/\fq} A(\fq) =\GKdim_{C/\fp} A(\fp) $$
    for all $\fp\in \MaxSpec C$. It is well-defined by regularity of dimension of the fibres~\autoref{rem::fibre_same_dim}. %which connectes to the truncation $A/A_{\geq 1}$.
    Because $A$ satisfies the $\chi$-condition \cite[Proposition 5.1]{artin1994noncommutative}, $E^i$
    is a finitely generated $C$-module~(see \autoref{ex::f.g.Ext}).
    By Grothendieck’s generic freeness lemma~\cite[Theorem 14.4]{eisenbud2013commutative}, there exists a nonzero element $h\in C$
    such that
    $$ (\bigoplus_{i=0}^{g+s}E^i)[h^{-1}]
    $$
    is a free $C[h^{-1}]$-module. %~\cite[Proposition 4.4~(3)]%{artin1999generic}.
    By \autoref{cor::torsion}~(3) together with \autoref{rem::central-localization},  $E^i$ is $C$-torsion for $0\leq i< g$. Thus
    $E^i[h^{-1}]
    $
    is the zero $C[h^{-1}]$-module in that prescribed range.
    In particular, if $\fp\in \Spec C$ is a closed point such that $\fp\not \in V(h)$, then
    $$ (E^i)_\fp \cong E^i_\fp=0$$
    for $0\leq i<g$. Since $\Spec C$ is smooth and irreducible of dimension $s$,
    $C_\fp$ is a local ring where the maximal ideal is generated by a regular sequence of length $s$. Let $g_1,\dots, g_s$ be such a generating set for the maximal ideal of $C_\fp$. Since $\fp\notin V(h)$,  by freeness $g_1,\dots, g_s$ is regular on $E^i_\fp$ for $i\le g+s$.
     
    Because $A(\fp)= A_\fp\otimes_{C_\fp} C_\fp/(g_1,\dots,g_s)$,  by~\autoref{prop::induction-Ext-commute-base-change}, $\Ext$ commutes with base change at $\fp\in D(h)$ giving
    $$\underline\Ext_{A(\fp)}^i(C/\fp,A(\fp))
    \cong E_\fp^i\otimes_{C_\fp} C_\fp/\fp
    $$
    for $i\leq \GKdim_{C/\fq }A(\fq)$.
    It follows that $$\depth(A\otimes_C C/\fp) \geq g,$$ 
    where the inequality is in fact an equality thanks to~\autoref{rem::inequality_depth_fbn_cm}.
    Thereby $A\otimes_C C/\fp$ is Artin--Schelter Cohen--Macaulay since $A\otimes_C C/\fp$ is Noetherian, PI and connected.
    In summary, Artin--Schelter Cohen--Macaulayness descends to all fibres in $U = D(h)$.
    
    By repeating with $(A^{\mathrm{op}})$ and intersecting the resulting open sets, we obtain two-sided AS Cohen--Macaulayness. \qedhere
    \end{enumerate}
\end{proof}
%%%%%%%%%%%%%%%%%%%%%%%%%%%%%%%%%%%%%%%%%%%%%%%%%%%%%%%%%%%%%%
%%%%%%%%%%%%%%%%%%%%%%%%%%%%%%%%%%%%%%%%%%%%%%%%%%%%%%%%%%%%%%
\begin{example}[Commutative rings]
    Commutative rings are PI rings. Hence, the result aligns with the openness of Cohen--Macaulay loci arising from flat maps of finite presentation between commutative rings~\cite[Tag 00RD]{stacks-project}.
\end{example}
%%%%%%%%%%%%%%%%%%%%%%%%%%%%%%%%%%%%%%%%%%%%%%%%%%%%%%%%%%%%%%
%%%%%%%%%%%%%%%%%%%%%%%%%%%%%%%%%%%%%%%%%%%%%%%%%%%%%%%%%%%%%%
\begin{example}[Quantum plane]\label{ex::quantum_planes_generically_CM}
    Let $C=\C[t]$ and consider the parametric quantum plane $A=C\langle x,y\rangle/(xy-tyx)$, \textit{i.e.} the parametric skew polynomial ring in two variables. The family is flat since $A$ is torsion-free over $C[t]$. We observe that specialization given by maximal ideals $(t-q)\subseteq C$ for $q\in \C\setminus\{0\}$, $$A\otimes_{C} C/(t-q)\cong \C\langle x,y\rangle/(xy-qyx)$$ is a Zhang twist algebra of the polynomial ring $\C[x,y]$ and therefore is AS Cohen--Macaulay~\cite{zhang1996twisted}.
\end{example}
%%%%%%%%%%%%%%%%%%%%%%%%%%%%%%%%%%%%%%%%%%%%%%%%%%%%%%%%%%%%%%
We note that, in the GK–Cohen–Macaulay case, one may not assume that modules that are finitely generated over $A$ are finitely generated over a specialization $A\otimes_C C/\fq$. Furthermore, even when adding a grading assumption on the module to use a similar scheme on a subset of modules, one cannot assume that the collection of modules to be annihilated is countable.
Consequently, without additional assumptions, the approach of \autoref{lem::genAS-CM} cannot be applied directly to prove that the GK–Cohen–Macaulay property holds for the very general fibres.

\ifproofs{\color{blue}In \autoref{sec::PI}, we adopt an alternative approach to obtain an extension of the Hochster–Roberts Theorem to the Cohen–Macaulay property in PI rings, which does not rely on the genericity of the proprety on the fibres.}\fi
%%%%%%%%%%%%%%%%%%%%%%%%%%%%%%%%%%%%%%%%%%%%%%%%%%%%%%%%%%%%%%
%%%%%%%%%%%%%%%%%%%%%%%%%%%%%%%%%%%%%%%%%%%%%%%%%%%%%%%%%%%%%%
\ifGorenstein
\subsubsection{Genericity of Gorenstein}
If we were brave, we could still push the analogy a little further by looking at the Artin–Schelter Gorenstein property.
%%%%%%%%%%%%%%%%%%%%%%%%%%%%%%%%%%%%%%%%%%%%%%%%%%%%%%%%%%%%%%
%%%%%%%%%%%%%%%%%%%%%%%%%%%%%%%%%%%%%%%%%%%%%%%%%%%%%%%%%%%%%%
\begin{proposition}\label{prop::generic_AS_G_fibres}
    Let $\K$ be an algebraically closed field,  let $C$ be a finitely generated regular $\K$-integral domain and let
    $A = \bigoplus_{i\in\N} A_i$ be an $\N$-graded, affine, Noetherian, and %faithfully 
    flat $C$-algebra $(C=A_0\subseteq  Z(A))$. Suppose $\Spec C$ is
    irreducible and smooth and  $\fq\subseteq C$ is a maximal ideal
    such that the fibre algebra $A(\fq) = A\otimes_C C/\fq$ is Artin–Schelter
    Gorenstein with $d := \id_{A(\fq)}A(\fq)$.
    \begin{enumerate}
    \item If $\K$ is uncountable and $A$ satisfies the $\chi$-condition, then for every $\fp$ in the complement of a countable union of proper Zariski-closed subsets of $\MaxSpec C$, $\underline\Ext_{A(\fp)}^\bullet(C/\fp,A(\fp))$ is concentrated in degree $d$ with $$\underline\Ext_{A(\fp)}^{d}(C/\fp,A(\fp)) \cong \underline\Ext_{A}^{d}(A/A_{\geq 1},A)\otimes_C C/\fp.$$
    \item If $A$ is PI, then there exists a nonempty Zariski-open set $ U\subseteq \Spec C$ such that for all closed points
    $\fp\in U$, $\id_{A(\fp)}A(\fp)=d$  and $\underline\Ext_{A(\fp)}^\bullet(C/\fp,A(\fp))$ is concentrated in degree $d$ with $$\underline\Ext_{A(\fp)}^{d}(C/\fp,A(\fp)) \cong \underline\Ext_{A}^{d}(A/A_{\geq 1},A)\otimes_C C/\fp\neq 0.$$
    \end{enumerate}
\end{proposition}
%%%%%%%%%%%%%%%%%%%%%%%%%%%%%%%%%%%%%%%%%%%%%%%%%%%%%%%%%%%%%%
%%%%%%%%%%%%%%%%%%%%%%%%%%%%%%%%%%%%%%%%%%%%%%%%%%%%%%%%%%%%%%
\begin{proof}
Let $s=\dim C$. For $\fp\in \Spec C$, write $$ \fm:=A_{\ge1},\qquad A(\fp):=A\otimes_C C/\fp, \qquad  d:=\id_{A(\fq)}A(\fq), $$ and, for $i\in\N$, set $$ E^i:=\underline\Ext_A^i(A/A_{\ge1},A) \qquad\text{and}\qquad  E_\fp^i:=(E^i)_\fp \cong \underline\Ext_{A_\fp}^i (A_\fp/(A_\fp)_{\ge 1},A_\fp). $$
Then the $E^i$ are finite $C$-modules for all $i\in \N$~(see \autoref{ex::f.g.Ext}).
By Grothendieck’s generic freeness lemma~\cite[Theorem 14.4]{eisenbud2013commutative} %\cite{artin1999generic}
, there is a nonzero $h_i\in C$ such that $ E^i[h_i^{-1}] $
is free over $C[h_i^{-1}]$ for each $i\in \N$.

\begin{enumerate}[leftmargin=*]
    \item Choose $\fp\in \MaxSpec C$ with $\fp\not\in V(h_i)$ for all $i$. Such $\fp$ exists by countable avoidance over the uncountable field $\K$; \textit{i.e.} $ \bigcap_{i\in\mathbb N}D(h_i) $ is nonempty. By smoothness and irreducibility of $\Spec C$,
    $C_\fp$ is a local ring where the maximal ideal is generated by a regular sequence of length $s$. Let $g_1,\dots, g_s$ be such a generating set for the maximal ideal of $C_\fp$.
    \begin{itemize}
    \item Since $\fp\notin V(h_i)$, $E^i_\fp =0$
    for $i\neq d$. By \autoref{cor::torsion}~(4) and \autoref{rem::central-localization}, $\underline\Ext_A^i(A/A_{\geq 1},A)$ is $C$-torsion for every $i\neq d$.
    Thus, for $ i\neq d$, $$E^i [h_i^{-1}]$$ is both free and torsion over $C[h_i^{-1}]$, and is therefore zero.
    %%%%%
    \item Since  $\fp\notin V(h_d)$, $g_1,\dots,g_s$ is a regular sequence on $E_\fp^d$.
    \end{itemize}
    When considering the localized algebra $A_\fp$ together with the sequence $g_1,\dots,g_s$, where
    $$
    A(\fp)\cong
    A_\fp\otimes_{C_\fp}
    C_\fp/(g_1,\dots,g_s),
    $$  \autoref{prop::induction-Ext-commute-base-change} yields $$\underline\Ext_{A(\fp)}^i(C/\fp,A(\fp)) \cong E_\fp^i\otimes_{C_\fp} C_\fp/(g_1,\dots,g_s)$$ for all $i\in \N$. By compatibility of $\Ext$ with localization, $$ E_\fp^i\otimes_{C_\fp} C_\fp/(g_1,\dots,g_s) \cong E^i\otimes_C C/\fp. $$
    %%%%%%%%
    \item
    Now, assume $A$ is PI. Then it follows that
    $$d:=\id_{A(\fq)}A(\fq) =\GKdim_{C/\fq}A(\fq) =\depth A(\fq),$$
    with $$\GKdim_{C/\fq}A(\fq)=\GKdim_{C/\fp}A(\fp),$$ for all $\fp\in \MaxSpec C$ by \autoref{rem::fibre_same_dim}.
    Define $$U := \bigcap_{0\le i\le d+s+1} D(h _i). $$ Then $U$ is nonempty because it is defined as the complement of a finite union and each $V(h_i)$ is proper.
    Taking $\fp\in U$ ensures that for $0\leq i\leq d+1$
    $$\underline\Ext_{A(\fp)}^{i}(C/\fp, A(\fp))=\begin{cases}
    0 & i<d\\
    E_\fp^d\otimes_C C/\fp &i=d\\0 &i=d+1
    \end{cases}.$$
    We note that $\underline\Ext_{A(\fp)}^{d}(C/\fp, A(\fp))\neq0$ as otherwise $\depth A(\fp)$ would be strictly larger than $\GKdim_{C/\fp} A(\fp)$ contradicting \autoref{rem::inequality_depth_fbn_cm}. In particular, $A(\fp)$ is PI, Noetherian, hence satisfies the $\chi$-condition~\cite[Proposition 5.1]{artin1994noncommutative}, and $A(\fp)$ is Artin–Schelter Cohen–Macaulay. Thus, $A(\fp)$ admits a balanced dualizing complex of the form $M[n]$ for a bi-module $M$~\cite{jorgensen1999properties}, or equivalently, $A(\fp)$ is a graded factor of an AS Gorenstein algebra~\cite{jorgensen1999properties}.
    Consequently $A(\fp) $ %is both Noetherian and PI, it
    %satisfies the $\chi$-condition, it
    obeys the no-holes theorem~\cite[Theorem 1.4]{li2025commonly}\cite[Theorem 4.8]{jorgensen1997local}, \textit{i.e.}
    the set $$ \{i\mid \underline\Ext_{A(\fp)}^{i}(C/\fp, A(\fp)) \neq 0\} $$ cannot exhibit any gap from the smallest nonzero degree up to $\id_{A(\fp)}A(\fp)$. Consequently, $$\id_{A(\fp)}A(\fp)=d\qquad
    \text{and} \qquad \underline\Ext_{A(\fp)}^{i}(C/\fp, A(\fp))=0\quad  \text{when} \quad(i>d).$$
    \end{enumerate}
    The above also applies to $A^{\mathrm{op}}$ with a symmetric argument.
\end{proof}
%%%%%%%%%%%%%%%%%%%%%%%%%%%%%%%%%%%%%%%%%%%%%%%%%%%%%%%%%%%%%%
%%%%%%%%%%%%%%%%%%%%%%%%%%%%%%%%%%%%%%%%%%%%%%%%%%%%%%%%%%%%%%
\begin{lemma}[Genericity AS Gorenstein for flat families of algebras parametrized by affine smooth irreducible scheme]\label{lem::generic_AS_G_fibres}
    Let $\K=\overline \K$ be a field and let $C$ be a finitely generated regular $\K$-integral domain. Let $A=\bigoplus_{i\in\N}A_i$ be an affine, Noetherian, %faithfully 
    flat $\N$-graded $C$-algebra with $C= A_0\subseteq Z(A)$. Suppose that $\fq \subseteq C$ is a maximal ideal such that $A(\fq):=A \otimes_C C/\fq$ is Artin–Schelter Gorenstein. If $A$ is PI, then there exists a nonempty Zariski-open set $W\subseteq \Spec C$ such that for all closed points $\fp\in W$, $A(\fp):=A \otimes_C C/\fp$ is Artin–Schelter Gorenstein.
\end{lemma}
%%%%%%%%%%%%%%%%%%%%%%%%%%%%%%%%%%%%%%%%%%%%%%%%%%%%%%%%%%%%%%
%%%%%%%%%%%%%%%%%%%%%%%%%%%%%%%%%%%%%%%%%%%%%%%%%%%%%%%%%%%%%%
\begin{proof}
    Set $A(\fp):= A\otimes_C C/\fp$ for all $\fp\in \MaxSpec C$ and $E^i:= \underline\Ext_{A}^{i}(A/A_{\geq 1},A)$ for all $i\in \N$. We assume $A(\fq)$ is Artin–Schelter Gorenstein, Noetherian and PI, hence $$d:=\id_{A(\fq)}A(\fq) =\GKdim_{C/\fq}A(\fq) =\depth A(\fq),$$  where $$\GKdim_{C/\fq}A(\fq)=\GKdim_{C/\fp}A(\fp),$$ for all $\fp\in \MaxSpec C$ by \autoref{rem::fibre_same_dim}. Thanks to \autoref{prop::generic_AS_G_fibres} there exists an open set $U_1\subseteq \Spec C$ such that if $\fp\in U_1$ is a closed point, then $\mathrm{id}_{A(\fp)}A(\fp)=d$  and
    \begin{equation}\label{eq::concentration-gorenstein}E^i(\fp):=\underline\Ext_{A(\fp)}^{i}(C/\fp,A(\fp)) = \begin{cases}
    0&\text{if } i\neq d\\
    E^d\otimes_C C/\fp\neq 0&\text{if } i= d.
    \end{cases}
    \end{equation}
    
    All that is left to prove is that there exists a nonempty Zariski-open set $W\subseteq U_1$ such that for all closed points $\fp\in W$ $$\dim_{C/\fp}(E^d(\fp))=1.$$
     We first observe that for all closed points $\fp \in U_1$, $\dim_{C/\fp}(E^d(\fp))\geq 1$. 
    
    Since $A$ satisfies the $\chi$-condition, $E^d$ is a finitely generated graded $C$-module (see~\autoref{ex::f.g.Ext}). %Define $\mathcal F(x):= \tilde E^d$
    %\otimes_C \kappa(x)$ for $x\in \Spec C$ and $\kappa(x)$ is the residue field of the point $x$. 
    Since $E^d$ is finitely generated as a $C$-module, we may define the coherent sheaf $\mathcal F :=\tilde{E^d}$. 
    % In particular,
    % $\mathcal F(\fp) = E_\fp$ for $\fp\in \MaxSpec C$.
    Therefore, the map $$x\in \Spec C \mapsto \dim_{\kappa(x)}(\mathcal F(x))$$ 
    is upper semicontinuous, \textit{i.e.}  $$U_2 := \{ x\in\Spec C | \dim_{\kappa(x)} (E^d\otimes_C\kappa(x)) \le1 \}$$ is a Zariski-open set. Since we assume $A(\fq)$ is Artin--Schelter Gorenstein, $$\dim_{C/\fq}(E^d(\fp))=\dim_{C/\fq}(E^d\otimes_C C/\fp)=1,$$ meaning $U_2$ is not empty.\\
    
    It follows that for any closed point $\fp\in W:=U_1\cap U_2$,
    $$\dim_{C/\fp}(E^d(\fp))=\dim_{C/\fp}(E^d\otimes_C C/\fp)=1,$$
    and equivalently, by \eqref{eq::concentration-gorenstein} since $\fp\in U_1$, \begin{equation}\label{eq::generic-ASG1}
    \underline\Ext_{A(\fp)}^{i}(C/\fp,A(\fp)) \cong \begin{cases} 0&\text{if } i\neq d\\
    E(\fp) \cong \K(\ell_\fp) &\text{if } i= d
    \end{cases}
    \end{equation}
    for some $\ell_\fp\in \Z$. 
    
    Given that $C$ is central,
    we can repeat the argument on the opposite ring to obtain $W^{\mathrm{op}}$ such that for every closed point $\fp\in W^{\mathrm{op}}$,
    \begin{equation}\label{eq::generic-ASG2}
    \underline\Ext_{A^{\mathrm{op}}(\fp)}^{i}(C/\fp,A^{\mathrm{op}}(\fp)) \cong \begin{cases} 0&\text{if } i\neq d\\
    \K(\ell_\fp') &\text{if } i= d.
    \end{cases}
    \end{equation}
    for some $\ell_\fp'\in \Z$. By taking $\fp$ in the two loci ($W\cap W^{\mathrm{op}}$), \eqref{eq::generic-ASG1} and \eqref{eq::generic-ASG2} holds and $\ell_\fp = \ell_\fp'$ by symmetry of the balanced dualizing complex ($A(\fp)$-bimodule). 
\end{proof}
%%%%%%%%%%%%%%%%%%%%%%%%%%%%%%%%%%%%%%%%%%%%%%%%%%%%%%%%%%%%%%
%%%%%%%%%%%%%%%%%%%%%%%%%%%%%%%%%%%%%%%%%%%%%%%%%%%%%%%%%%%%%%
We end this section with the following question.
%%%%%%%%%%%%%%%%%%%%%%%%%%%%%%%%%%%%%%%%%%%%%%%%%%%%%%%%%%%%%%
%%%%%%%%%%%%%%%%%%%%%%%%%%%%%%%%%%%%%%%%%%%%%%%%%%%%%%%%%%%%%%
\begin{question}\label{quest::genericity-AS-regular}
    Let $\K=\overline \K$ be a field and let $C$ be a finitely generated regular $\K$-integral domain. Further, let $A=\bigoplus_{i\in\N}A_i$ be an affine, Noetherian, flat $\N$-graded $C$-algebra with $C= A_0\subseteq Z(A)$. Suppose that $\fq\subseteq C$ is a maximal ideal such that $$A(\fq):=A\otimes_C C/\fq$$ is Artin–Schelter regular. Is there an open neighbourhood of $q$ such that the specialization of $A$ is Artin–Schelter regular?
\end{question}
%%%%%%%%%%%%%%%%%%%%%%%%%%%%%%%%%%%%%%%%%%%%%%%%%%%%%%%%%%%%%%
%%%%%%%%%%%%%%%%%%%%%%%%%%%%%%%%%%%%%%%%%%%%%%%%%%%%%%%%%%%%%%
We leave this question open for the time being. \autoref{quest::genericity-AS-regular} would be interesting, as it may establish a stronger parallel between Artin–Schelter regularity and flatness, and it could also provide support for an alternative non-commutative Chevalley–Shephard–Todd theorem for deformations of commutative rings and infinite groups. This question mostly boils down to demonstrating that finite global dimension is an open property of flat morphisms or finding a counterexample that disproves it.\fi
%%%%%%%%%%%%%%%%%%%%%%%%%%%%%%%%%%%%%%%%%%%%%%%%%%%%%%%%%%%%%%
%%%%%%%%%%%%%%%%%%%%%%%%%%%%%%%%%%%%%%%%%%%%%%%%%%%%%%%%%%%%%%

\section{AS Cohen–Macaulay and the vanishing of the Ext functor in group invariants}\label{sec::git}
We now look at the significance of the genericity of AS Cohen--Macaulayness for group invariants. Hereinafter, we consider some hypotheses often realized by parametrized families of deformations of polynomial rings:
\begin{itemize}
\item[\textbf{(H1)}] $\K=\overline{\K}$ and $C$ is a finitely generated commutative regular $\K$-algebra that is a domain;
\item[\textbf{(H2)}] $A$ is a Noetherian ring;
\item[\textbf{(H3)}] $A=\bigoplus_{i\in \N}A_i$ is an affine, %faithfully 
flat, $\N$-graded $C$-algebra ($C=A_0\subseteq Z(A)$).
\end{itemize}
We further account for groups with action over our algebra that satisfy the following assumptions:
\begin{itemize}
\item[\textbf{(G1)}] $G\leq \Aut_{\mathrm{gr}}(A)$ is a linearly reductive affine algebraic group with rational action on $A$;
\item[\textbf{(G2)}] $G$ fixes $C$, \textit{i.e.} $C^G=C$.
\end{itemize}
We now prove one of the main results of this note.
%%%%%%%%%%%%%%%%%%%%%%%%%%%%%%%%%%%%%%%%%%%%%%%%%%%%%%%%%%%%%%
%%%%%%%%%%%%%%%%%%%%%%%%%%%%%%%%%%%%%%%%%%%%%%%%%%%%%%%%%%%%%%
\begin{theorem}[Generic Hochster–Roberts Theorem for flat families of noncommutative algebras]\label{thm::Hochster-commutative-deformation}
    Suppose $A$ and $C$ satisfy \textbf{(H1)}, \textbf{(H2)} \& \textbf{(H3)}. If there exists a maximal ideal $\fq\subseteq C$ such that $A\otimes C/\fq$ is a regular commutative ring
    $$\begin{tikzcd}
    A\arrow[r]& A(\fq) :=A\otimes_C C/\fq\\
    C\arrow[r]\arrow[u,hook,"flat"]&  C/\fq\arrow[u, hook]
    \end{tikzcd},$$
    then for $G\leq \Aut_{\mathrm{gr}}(A)$ that realizes \textbf{(G1)} \& \textbf{(G2)}, the following hold.
    \begin{itemize}
    \item \textbf{(The uncountable case.)} If $\K$ is uncountable, %of characteristic $0$,
    then there exists a very general set of Artin–Schelter Cohen–Macaulay specializations of $A^G$ (\textit{i.e.} $A^G\otimes_C C/\fp$ is AS-CM for all $\fp\in\MaxSpec C$ in the complement of a countable union of hypersurfaces).
    \item \textbf{(The PI case.)} If $A$ is PI, then generic specializations of $A^G$ (\textit{i.e.} $A^G\otimes_C C/\fp$ for all $\fp\in\MaxSpec C$ in a Zariski-open set) are Artin–Schelter Cohen–Macaulay.
    \end{itemize}
\end{theorem}
%%%%%%%%%%%%%%%%%%%%%%%%%%%%%%%%%%%%%%%%%%%%%%%%%%%%%%%%%%%%%%
%%%%%%%%%%%%%%%%%%%%%%%%%%%%%%%%%%%%%%%%%%%%%%%%%%%%%%%%%%%%%%
\begin{proof}
    Since $C$ is fixed by $G$ and $G$ acts rationally,
    \begin{itemize}
    \item $A^G$ is a Noetherian $C$-algebra. If  $I_\bullet = {I_1\subseteq I_2\subseteq\cdots}$ is an ascending chain of left ideals of $(A^G)$ then
    $AI_1\subseteq AI_2\subseteq\cdots$ is a chain of left ideals in $A$. Since $A$ is Noetherian, the chain of ideals of $A$ must eventually stabilize. Since $G$ is linearly reductive and acts rationally on $A$, there exists a Reynolds operator $\rho:A\to A^G$ (a morphism of $\K$-vector spaces). In particular $\rho$ is a $A^G$-bi-module retraction (\textit{i.e.} if $\pi:A^G\to A$ then $\rho \circ \pi= id_{A^G}$). Note that $$\rho(AI_1)\subseteq \rho(AI_2)\subseteq\cdots$$ stabilizes. By retraction property $\rho(AI_i)= I_i$, so the chain $I_\bullet$ stabilizes in $A^G$. Therefore, $A^G$ is also Noetherian.
    \item $A^G$ is flat over $C$. Since $G$ is linearly reductive, the Reynolds operator is $C$-linear and gives that $A^G$ is a summand of $A$ as a $C$-module. Hence,  the flatness of $A$ implies the flatness of $A^G$.
    \item The fibres behave well under taking the invariants, meaning that for all $\fp\in \MaxSpec C$, we have that $(-)^G$ commutes with taking the specialization $$(A\otimes_C C/\fp)^G \cong A^G\otimes_C C/\fp.$$
    %inspired by assistance suggestion for clarification
    \item $A^G$ is an affine $C$-algebra. Since $G$ contains graded graded automorphism, $A^G$ is $\N$-graded and $(A^G)_i\subseteq A_i$. In particular $(A^G)_0=C$. Consider the graded ideal $(A^G)_{\geq 1}$, then $(A^G)_{\geq 1}$ is finitely generated since $A^G$ is Noetherian. It follows that $A$ is finitely generated as a $C$-algebra.
    \end{itemize}
    
    By the Hochster–Roberts Theorem, $A^G\otimes_C C/\fq$ is Cohen–Macaulay. Because $A^G\otimes_C C/\fq$ is commutative, $\N$-graded, and Noetherian, it is further Artin–Schelter Cohen–Macaulay, PI and satisfies the $\chi$-condition.
    
    If $\K$ is uncountable, as a consequence of \autoref{lem::genAS-CM}, any fibres above $\fp\in\MaxSpec C$, for $\fp$ that lie outside the union of countably many hypersurfaces, are Artin--Schelter Cohen--Macaulay.\\
    
    If $A$ is PI, then $A^G$ is PI since subrings of PI rings are PI and $A^G$ automatically satisfies the $\widehat{\chi}$-condition (even the $\chi$-condition, in fact)~\cite[Theorem 8.3]{artin1994noncommutative}. By \autoref{lem::genAS-CM}, the locus of the \textit{bad} fibres is contained in a Zariski-closed set.
\end{proof}
%%%%%%%%%%%%%%%%%%%%%%%%%%%%%%%%%%%%%%%%%%%%%%%%%%%%%%%%%%%%%%
%%%%%%%%%%%%%%%%%%%%%%%%%%%%%%%%%%%%%%%%%%%%%%%%%%%%%%%%%%%%%%
This notably holds for skew polynomial rings.
%%%%%%%%%%%%%%%%%%%%%%%%%%%%%%%%%%%%%%%%%%%%%%%%%%%%%%%%%%%%%%
%%%%%%%%%%%%%%%%%%%%%%%%%%%%%%%%%%%%%%%%%%%%%%%%%%%%%%%%%%%%%%
\begin{example}[Skew polynomial rings]\label{ex::parametrisation_skew_CM}
    Let $V = \{p_{i,j}^{\pm1}\mid 1 \leq i < j \leq n\}$. We denote the commutative polynomial ring over $V$ by $ \C[V]$.\
    
    We consider the parametric family of skew polynomial rings given by 
    $A = \C[V]\langle x_1,\dots,x_n\rangle$  $(\C[V]= A_0\subseteq Z(A))$, where  $x_1,\dots,x_n$ are of degree $1$ and subject to the constraint
    $$x_ix_j=p_{i,j}x_jx_i.$$
    Since the parameters $p_{i,j}$ are invertible, $A$ satisfies the $\chi$-condition. But $A$ is not PI. If one fixes $p_{i,j}=1$ for all $i<j$, then one obtains a polynomial ring in $n$ variables. Now, let $G \leq \Aut_{\mathrm{gr}}(A)$ be a group that fixes $\C[V]$. If $G$ is linearly reductive and acts rationally on $A$ and fixes $\C[V]$, the ring of invariants $$A^G\otimes_{\C[V]}\C[V]/\bigcup_{1 \leq i < j \leq n}(p_{i,j}-1)$$ is Cohen--Macaulay by the Hochster--Roberts Theorem. Thence, $A^G/\bigcup_{1 \leq i < j \leq n}(p_{i,j}-\lambda_{i,j} )$ is AS Cohen--Macaulay for 
    generic $\lambda_{i,j}\in \C$. Hence, for a given $G$, the conclusion of Hochster--Roberts extends to very general (skew) quantization of a polynomial ring.
\end{example}
%%%%%%%%%%%%%%%%%%%%%%%%%%%%%%%%%%%%%%%%%%%%%%%%%%%%%%%%%%%%%%
%%%%%%%%%%%%%%%%%%%%%%%%%%%%%%%%%%%%%%%%%%%%%%%%%%%%%%%%%%%%%%
\subsection{AI declaration}

The ideas and results of this note are original. They were developed by the author and refined through interactions with Jason Bell and Matthew Satriano.

Once a first version of the manuscript was complete, a Large Language Model (LLM) was used to identify typos and errors, make stylistic improvements, and enhance the quality of the English in some sections. We incorporated or adapted some suggestions, either in part or in full, while maintaining the original voice and approach. In particular, the process proved useful for identifying errors, including indexing and shift errors, as well as small gaps in certain arguments. Some of these gaps involved commonly known facts that were originally omitted but whose inclusion improves readability and understanding, \textit{e.g.}, clarifications concerning the spreading-out-from-a-stalk argument in \autoref{rem::central-localization} and details of the factorization in \autoref{prop::descend_hat_chi}.

The process was iterative, with each revision checked to ensure that the identified gaps had been addressed and that no new detectable errors had been introduced. The author also independently verified every suggestion and the mathematical correctness of the arguments.

Early in the project, we also used an LLM to search for references and investigate whether existing methods had already solved or trivialized the problem. That search proved unfruitful and is therefore not reflected in the present note.

\printbibliography 

\end{document}